\documentclass[11pt]{article}
\usepackage[a4paper,margin=26mm]{geometry}

\usepackage[OT1]{fontenc}
\usepackage[cmex10]{amsmath}
\usepackage{authblk}
\usepackage{amssymb,amsthm,mathtools,booktabs,array}
\usepackage{xcolor}
\usepackage{graphicx,tikz,float}
\usetikzlibrary{arrows.meta,positioning,calc}
\definecolor{refblue}{RGB}{31,85,125}
\definecolor{laworange}{RGB}{172,83,23}
\usepackage[numbers,sort&compress]{natbib}
\usepackage[colorlinks=true,linkcolor=blue!50!black,citecolor=blue!50!black,urlcolor=blue!50!black]{hyperref}
\newcommand{\R}{\mathbb R}
\newcommand{\E}{\mathbb E}
\newcommand{\PP}{\mathbb P}
\newcommand{\Gr}{\operatorname{Gr}}
\newcommand{\Var}{\operatorname{Var}}
\newcommand{\rank}{\operatorname{rank}}
\newcommand{\range}{\operatorname{range}}
\newcommand{\tr}{\operatorname{tr}}
\newcommand{\Law}{\operatorname{Law}}
\newcommand{\op}{\mathrm{op}}
\newcommand{\TV}{\mathrm{TV}}
\newcommand{\G}{\mathcal G}
\newcommand{\V}{\mathcal V}
\newcommand{\InvariantRefs}{\mathfrak R_p^{\,O}}
\newcommand{\Kclass}{\mathfrak K_p}
\newcommand{\Ball}{\mathsf B}

\newtheorem{theorem}{Theorem}[section]
\newtheorem{lemma}[theorem]{Lemma}
\newtheorem{proposition}[theorem]{Proposition}
\newtheorem{corollary}[theorem]{Corollary}
\theoremstyle{definition}
\newtheorem{definition}[theorem]{Definition}
\newtheorem{example}[theorem]{Example}
\numberwithin{equation}{section}
\allowdisplaybreaks[2]

\title{Population Theory for Conditional-Mean Dimension Reduction \\under Invariant Radon Domination}
\author[1]{Andrey Kofnov}
\affil[1]{Institute of Statistics and Mathematical Methods in Economics, TU Wien}
\date{December 2026}
\begin{document}
\maketitle

\begin{abstract}
The expected conditional variance of a response given a linear
observation measures the smallest mean-square prediction error
achievable from that observation. We study this population criterion
when the predictor law is dominated by an orthogonally invariant Radon
measure $\lambda$. For every Borel function $f:\R^p\to\R$ with $f(X)\in L^2(\PP)$,
the criterion for the response $f(X)$ is continuous on the Grassmannian.
The admissible class includes predictor laws with Lebesgue densities,
laws with densities relative to spherical surface measures, singular
radial laws, and mixtures of these components, possibly including
a point mass at the origin.

Continuity and compactness ensure the existence of an optimal
observation subspace at every prescribed dimension. For a deterministic response, a zero minimum at dimension $k$
is equivalent to almost-sure recovery of the response from a
$k$-dimensional linear observation, and the minimizer set then consists precisely of the sufficient
subspaces of the prescribed dimension. For an arbitrary
square-integrable response $Y$, the prediction criterion decomposes into
the irreducible error $\E[\Var(Y\mid X)]$ and the corresponding criterion
for the conditional mean $\E[Y\mid X]$. Every population minimizing
sequence approaches the compact set of minimizers in Grassmannian
distance.

Explicit calculations for spherical and mixed-dimensional
predictor laws illustrate the results.
\end{abstract}

\section{Introduction}\label{sec:intro}

In regression problems with many predictors, much of the information
relevant to prediction may be retained by a few suitably chosen linear
combinations. Different choices of these combinations generally lead to
different prediction errors. At a prescribed dimension, it is therefore
natural to ask whether there exists a linear observation that achieves the
smallest possible error. This question is particularly important when the
error can be made arbitrarily small: an attained zero minimum provides an
exact sufficient reduction of the predictor.

Let $X\in\R^p$ be a random predictor, fix $1\le k\le p$, and consider an
observation $B^\top X$, where $B\in\R^{p\times k}$ has full column rank. For
a Borel function $f:\R^p\to\R$ with $f(X)\in L^2(\PP)$, the best predictor
of $f(X)$ in mean-square error based on $B^\top X$ is the conditional mean
$\E[f(X)\mid B^\top X]$. Writing $S=\range(B)$, we define
\[
    \V_{f,k}(S)
    =\E\left|f(X)-\E[f(X)\mid B^\top X]\right|^2
    =\E[\Var(f(X)\mid B^\top X)].
\]
The criterion depends only on the subspace $S$, since a change of basis
within $S$ preserves the information contained in the observation. We call
$\V_{f,k}(S)$ the \emph{information floor} of $S$: it is the smallest
mean-square prediction error achievable from that observation.

We study the population optimization problem
\[
    V_{f,k}^{\inf}
    =
    \inf_{S\in\Gr(k,p)}\V_{f,k}(S),
\]
where $\Gr(k,p)$ is the Grassmannian of $k$-dimensional linear
subspaces of $\R^p$. Our main concern is the existence of an
observation space attaining this infimum. If
$V_{f,k}^{\inf}=0$, attainment gives a fixed subspace with a basis matrix
$B_\star$ and a Borel function $h$ such that
\[
    f(X)=h(B_\star^\top X)\qquad\PP\text{-a.s.}
\]
Continuity of the criterion on the compact Grassmannian is central to this
existence question. The difficulty is that as the observation spaces
$S_n=\range(B_n)$ approach $S=\range(B)$, the sigma-algebras
$\sigma(B_n^\top X)$ with respect to which the conditional expectations are
taken may also change. Convergence of the Euclidean projectors onto these
spaces therefore does not immediately imply convergence of the prediction
errors.

\paragraph{A motivating example.}
A zero infimum need not correspond to an observation with zero prediction
error, even in dimension two. Consider a random vector $X$ with distribution
\[
    \mu=\frac12N(0,I_2)+\frac14\delta_{(0,1)}
                       +\frac14\delta_{(0,-1)},
\]
and define the Borel response function
\[
    f(x)=
    \begin{cases}
        1, & x=(0,1),\\
       -1, & x=(0,-1),\\
        x_1, & \text{otherwise}.
    \end{cases}
\]
In particular, $\E[f(X)^2]=1$. For a one-dimensional observation, write
$b_\theta=(\cos\theta,\sin\theta)^\top$,
$S_\theta=\range(b_\theta)$, and $Z_\theta=b_\theta^\top X$, where
$-\pi/2\le\theta<\pi/2$. This parametrizes all lines in $\R^2$. Write
$V_f(\theta)=\V_{f,1}(S_\theta)$.

Under the Gaussian component, the coordinates along $S_\theta$ and its orthogonal complement are independent standard normal variables. Thus the conditional mean of $X_1$ given $Z_\theta$ is $\cos\theta\,Z_\theta$, and the corresponding conditional variance is $\sin^2\theta$.

The Gaussian component induces a continuous distribution of $Z_\theta$, whereas the two atoms project onto $\sin\theta$ and $-\sin\theta$. In particular, the Gaussian component assigns
zero probability to either of these observation values.

For $\theta\ne0$, the projected atoms are distinct. A Borel version of the conditional mean of the full response is therefore given by
\[
    h_\theta(z)=
    \begin{cases}
        1, & z=\sin\theta,\\
       -1, & z=-\sin\theta,\\
        \cos\theta\,z, & \text{otherwise}.
    \end{cases}
\]
The two atomic responses are recovered exactly, while the Gaussian component contributes a prediction error of $\sin^2\theta$ with probability weight $1/2$. Consequently,
\[
    \V_{f,1}(S_\theta)=\frac12\sin^2\theta,
    \qquad \theta\ne0.
\]

For $\theta=0$, both atoms project onto zero. Conditional on $Z_0=0$, their responses are $1$ and $-1$ with equal probability, so their conditional mean is zero and their conditional variance
is one. The Gaussian component is recovered exactly because $Z_0=X_1$ and $f(X)=X_1$ almost surely under that component. Since the two atoms together carry probability $1/2$, we obtain $\V_{f,1}(S_0)=1/2$.
Combining the two cases gives
\begin{equation}\label{eq:nonattainment-floor}
    \V_{f,1}(S_\theta)=
    \begin{cases}
        \frac12, & \theta=0,\\[2pt]
        \frac12\sin^2\theta, & \theta\ne0.
    \end{cases}
\end{equation}

\begin{figure}[htbp]
    \centering
    \includegraphics[width=.84\textwidth]{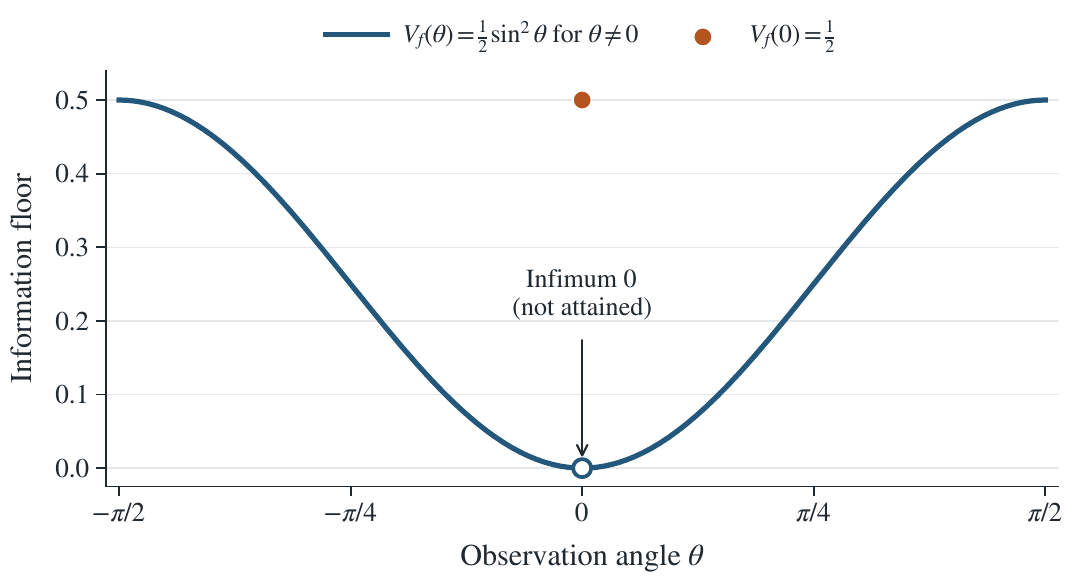}
    \caption{A population information floor with zero infimum that is not
    attained. As the observation angle approaches zero through nonzero
    values, the prediction error tends to zero. At $\theta=0$ the two
    distinct atomic responses have the same observed coordinate, and
    the error is $1/2$ (filled point). The open circle denotes the
    limiting value, not the value of the criterion at zero. The endpoints
    $-\pi/2$ and $\pi/2$ represent the same line.}
    \label{fig:nonattainment}
\end{figure}

Thus $\V_{f,1}(S_\theta)>0$ for every observation line, although
$V_{f,1}^{\inf}=0$. In particular, as $\theta\to0$ through nonzero angles,
$S_\theta$ converges to $S_0$, while the criterion tends to zero rather
than to $\V_{f,1}(S_0)=1/2$; see Figure~\ref{fig:nonattainment}.
Consequently, there is no Borel $h$ and no rank-one observation
$B^\top X$ from which $f(X)$ can be recovered exactly almost surely.
The two nonzero point masses place this distribution outside the
invariant-Radon-dominated class studied below: an orthogonally invariant
Radon measure in dimension two cannot assign positive mass to a nonzero
point, since its orthogonal orbit is an infinite compact circle. The
example motivates conditions under which the population criterion is
continuous and its infimum is attained.

Returning to the general setting, we use the fact that nearby
subspaces can be aligned by nearby orthogonal transformations.
This suggests considering predictor laws dominated by a reference
measure that remains invariant under such transformations.
Writing $\mu=\Law(X)$, we introduce the class
\[
    \Kclass
    =\{\mu\in\mathcal P(\R^p):\mu\ll\lambda
       \text{ for some }\lambda\in\InvariantRefs\},
\]
where $\mathcal P(\R^p)$ is the set of Borel probability measures and
$\InvariantRefs$ is the class of orthogonally invariant Radon measures on
$\R^p$. Such a reference satisfies $Q_\#\lambda=\lambda$ for every
$Q\in O(p)$. An admissible law has the form $\mu=\rho\lambda$, with a
nonnegative density $\rho$ of integral one. The reference measure remains
unchanged under orthogonal transformations, while $\rho$ may favor
particular directions or regions. This framework accommodates predictor laws with Lebesgue densities,
laws with densities relative to spherical surface measures, radial
laws with discrete or singular-continuous radii, and mixtures of
these components, possibly including a point mass at the origin.

The main contribution is a continuity theorem for the information floor
under invariant Radon domination. For predictors satisfying $\Law(X)\in\Kclass$, the paper establishes the following population results.

\begin{itemize}
    \item \textbf{Continuity of the population criterion.}
    For every $\mu\in\Kclass$ and every Borel function $f$ with
    $f(X)\in L^2(\PP)$, the map $S\mapsto\V_{f,k}(S)$ is continuous on
    $\Gr(k,p)$ (Theorem~\ref{thm:continuity}). The proof compares projected
    probability and response-weighted measures in total variation and
    controls the corresponding conditional-mean energies through a
    variational identity.

    \item \textbf{Attainment and sufficient representations.}
    At each prescribed dimension the population minimum is attained
    (Theorem~\ref{thm:attainment}). A zero minimum is equivalent to the
    existence of a sufficient linear representation of dimension at most
    $k$. In this case the minimizer set consists of all sufficient
    $k$-dimensional observation spaces
    (Corollary~\ref{cor:sufficiency}).

    \item \textbf{General square-integrable responses.}
    For $Y\in L^2(\PP)$, write $m(X)=\E[Y\mid X]$. The decomposition
    \[
        \V_{Y,k}(S)=\E[\Var(Y\mid X)]+\V_{m,k}(S)
    \]
    extends the continuity and attainment results to the general
    regression setting. The minimizing spaces are those of the conditional
    mean, and the irreducible prediction error is attained at dimension
    $k$ precisely when the conditional mean admits a sufficient linear
    representation of dimension at most $k$ (Section~\ref{sec:noise}).

    \item \textbf{Convergence to the population minimizer set.} A sequence of observation spaces is asymptotically optimal if and only if its Grassmannian distance to the compact set of population minimizers tends to zero (Proposition~\ref{prop:set-stability}). The examples in Section~\ref{sec:examples} illustrate the breadth of the admissible class and give explicit formulas for the prediction criterion under spherical and mixed-dimensional predictor laws.
\end{itemize}

\subsection{Relation to dimension reduction and invariant statistics}
\label{sec:related}

Classical sufficient dimension reduction (SDR) seeks subspaces that
preserve the conditional law of a response $Y$, that is,
$Y\perp\!\!\!\perp X\mid B^\top X$. The structural theory of reduction
spaces and central subspaces is developed in
\cite{cook1998,chiaromonte2002,cook2007}. In particular, the central subspace
is the intersection of all sufficient dimension-reduction spaces, provided
that the intersection is itself sufficient
\cite[Section~2]{chiaromonte2002}. Cook and Li
\cite[Section~2.2]{cookli2002} characterize reduction spaces for the
conditional mean through measurability of $\E[Y\mid X]$ with respect to
$B^\top X$. Cook and Ni \cite{cookni2005} develop a minimum-discrepancy
approach based on inverse regression, and Cook \cite{cook2018} discusses
the connections between SDR, principal components, and envelopes. Our
formulation concerns the mean-square prediction criterion at a fixed
dimension; its minimizers give sufficient conditional-mean reductions when
the irreducible prediction error is attained.

Minimum average variance estimation (MAVE) provides a closely related
prediction criterion. Xia et al.\ \cite[equations~(2.1)--(2.3)]{xia2002}
formulate conditional-mean dimension reduction through minimization of
average conditional variance and develop a local-linear estimation method.
In ridge approximation, Constantine et al.\
\cite[equations~(7)--(12)]{constantine2017} show that the conditional
average is the optimal ridge function in mean-square error for a fixed
subspace, and study the associated Grassmannian optimization problem.

The conditional variance estimator (CVE) of Fertl and Bura
\cite{fertl2022} provides a particularly close population formulation.
Their criterion averages conditional variances along affine subspaces
parallel to the orthogonal complement of the observation space.

For a given observation space $S\in\Gr(k,p)$, with $1\le k<p$,
let $B\in\R^{p\times k}$ and $V\in\R^{p\times(p-k)}$ be
orthonormal basis matrices for $S$ and $S^\perp$, respectively.
Then
\[
    x\in s_0+\range(V)
    \quad\Longleftrightarrow\quad
    B^\top x=B^\top s_0.
\]
In their regression setting, with the conditional distributions
along these affine subspaces understood in the sense of regular conditional probability, the population criterion of CVE satisfies

\[
    L(V)
    =
    \E[\Var(Y\mid B^\top X)]
    =
    \V_{Y,k}(S).
\]

Fertl and Bura establish continuity and compactness-based
attainment within an additive SDR model with independent errors,
a twice continuously differentiable predictor density and
regression link, and compact predictor support. Their ensemble extension
\cite{fertl2022ensemble} applies conditional-variance criteria to families
of transformed responses, connecting conditional-mean reductions to the
central subspace. The present continuity theorem holds for every Borel function
$f:\R^p\to\R$ with $f(X)\in L^2(\PP)$ whenever
$\Law(X)\in\Kclass$. In particular, it covers
predictor laws with Lebesgue densities, laws with densities relative
to spherical surface measures, singular radial laws, and mixtures of these components.

Pautrel and Portier \cite[Sections~2.1--2.3]{pautrel2026} formulate
conditional-mean dimension reduction through the same mean-square
prediction criterion and its decomposition into irreducible noise
and conditional-mean approximation error. They introduce a localized
MAVE criterion and establish a quantitative relationship between
its population minimizers and the outer product of gradients
under their smoothness and local covariance assumptions
\cite[Proposition~2.5]{pautrel2026}. They then develop Riemannian
stochastic optimization methods on the Stiefel manifold. Our result concerns the continuity and attainment of the underlying
population prediction criterion under invariant Radon domination.

Invariant measures and group actions have a well-established role in
statistics \cite{wijsman1990,eaton1989}. Densities relative to relatively
invariant measures are considered in \cite[Section~3.1]{kamiya2008},
while Berger, Pericchi, and Varshavsky \cite[p.~308]{berger1998} use
relatively invariant Radon measures in invariant Bayesian models.
Orthogonally invariant measures correspond to multiplier one in this
framework. Rotation-invariant Radon measures and their radial structure
also arise in harmonic analysis \cite[pp.~311--312]{aimar2001}.
Directional distributions \cite{mardia2000} and distributions on matrix
manifolds \cite{chikuse2003} provide further geometric context. Here we
use the invariant reference measure to compare the laws associated with
nearby linear observations, with the geometry of the parameter space
supplied by the Grassmannian \cite{edelman1998}.

\section{Input laws and the information-floor criterion}\label{sec:setting}
Let $(\Omega,\mathcal F,\PP)$ be a probability space and let
$X:\Omega\to\R^p$ be measurable, with law $\mu$. We fix $1\le k\le p$.
A deterministic response is specified by a Borel function $f:\R^p\to\R$
such that $f(X)\in L^2(\PP)$. Throughout, $L^2(\PP)$ denotes the real Hilbert space of
square-integrable random variables, identified up to $\PP$-almost
sure equality, with norm
\(
    \|U\|_2=\bigl(\E|U|^2\bigr)^{1/2}.
\) The unadorned norm $\|\cdot\|$ on a
finite-dimensional Euclidean space denotes the Euclidean norm. Other
function-space norms specify their underlying measure. General responses
$Y\in L^2(\PP)$ are considered in Section~\ref{sec:noise}.

We first recall the measure-theoretic properties used below. Let
$\mathcal B(\R^p)$ be the sigma-algebra generated by the open subsets of
$\R^p$. A nonnegative Borel measure is a countably additive map
$\lambda:\mathcal B(\R^p)\to[0,\infty]$ with $\lambda(\varnothing)=0$.
Throughout this paper, such a measure is called \emph{Radon} if it is
finite on compact sets,
\begin{equation}\label{eq:compact-finite}
 \lambda(K)<\infty\qquad\text{for every compact }K\subseteq\R^p,
\end{equation}
and is inner regular on every Borel set, meaning that
\begin{equation}\label{eq:inner-regular}
 \lambda(A)=\sup\{\lambda(K):K\subseteq A,\ K\text{ compact}\},
 \qquad A\in\mathcal B(\R^p).
\end{equation}
Thus compact subsets approximate the mass from inside. When $\lambda(A)<\infty$, this is equivalent to requiring, for each $\epsilon>0$, a compact $K\subseteq A$ with $\lambda(A)-\lambda(K)<\epsilon$. Formula~\eqref{eq:inner-regular} also covers sets of infinite measure: their compact subsets have arbitrarily large finite mass.

We distinguish the open ball $\Ball(x,r)=\{z\in\R^p:\|z-x\|<r\}$ from the closed ball $\overline{\Ball}(x,r)=\{z\in\R^p:\|z-x\|\le r\}$. Local finiteness means that each $x\in\R^p$ has an open neighborhood $U$ with $\lambda(U)<\infty$. On $\R^p$ it is equivalent to \eqref{eq:compact-finite}. Indeed, the closed ball $\overline{\Ball}(x,1)$ is compact, so compact finiteness gives
\[
 \lambda(\Ball(x,1))\le\lambda(\overline{\Ball}(x,1))<\infty.
\]
Conversely, if $\lambda$ is locally finite and $K$ is compact, choose a finite-measure open neighborhood $U_x$ of each $x\in K$. A finite subcover $U_{x_1},\ldots,U_{x_m}$ then gives
\[
 \lambda(K)\le\sum_{j=1}^m\lambda(U_{x_j})<\infty.
\]

Outer regularity is a consequence of our convention on $\R^p$. This space is locally compact, Hausdorff, and second countable, so Folland's regularity theorem \cite[Theorem~7.8]{folland1999} applies to every Borel measure satisfying \eqref{eq:compact-finite}. In particular,
\begin{equation}\label{eq:outer-regular}
 \lambda(A)=\inf\{\lambda(U):A\subseteq U,\ U\text{ open}\},
 \qquad A\in\mathcal B(\R^p).
\end{equation}
For $\lambda(A)<\infty$, outer regularity means that, for every
$\epsilon>0$, there is an open set $U\supseteq A$ with
$\lambda(U)-\lambda(A)<\epsilon$. We use \emph{regular} to mean
both inner and outer regularity on Borel sets. On $\R^p$, these
properties also follow from compact finiteness by the cited regularity
theorem. We retain inner regularity in the definition because it makes
the approximation property explicit.

A Radon measure may have infinite total mass and unbounded support. In particular, every nondegenerate Gaussian predictor law on
$\R^p$ is admissible through absolute continuity with respect to Lebesgue measure.

Throughout, $\lambda_p$ denotes Lebesgue measure on $\R^p$. For $r>0$, surface measure on the sphere $r\mathbb{S}^{p-1}$ is regarded as a Borel measure on $\R^p$ and denoted by $\tau_r$:
\[
 \tau_r(A)=\mathcal H^{p-1}(A\cap r\mathbb{S}^{p-1}),
 \qquad A\in\mathcal B(\R^p),
\]
where $\mathbb{S}^{p-1}=\{x\in\R^p:\|x\|=1\}$ and $\mathcal H^{p-1}$ is $(p-1)$-dimensional Hausdorff measure. For $p=1$, this is counting measure on $\{-r,r\}$. Only compact sets are required to have finite mass: $\lambda_p$ is Radon even though $\lambda_p(\R^p)=\infty$, while $\tau_r$ and the point mass $\delta_0$ are finite Radon measures. Regularity concerns approximation by topological sets, so it accommodates volume, surface, and atomic measures without requiring translation invariance or absolute continuity with respect to $\lambda_p$. Detailed examples appear in Section~\ref{sec:examples}.

Two properties of Radon measures are particularly useful in the
continuity proof. First, continuous compactly supported functions, whose
space is denoted by $C_c(\R^p)$, are dense in $L^1(\lambda)$
\cite[Proposition~7.9]{folland1999}. Second, each compact ball has finite
measure, which allows uniform approximation on that ball to be used in
an $L^1$ estimate. Moreover,
\[
    \R^p=\bigcup_{m=1}^{\infty}\overline \Ball(0,m),
    \qquad \lambda(\overline \Ball(0,m))<\infty,
\]
so $\lambda$ is sigma-finite, as required for the Radon--Nikodym theorem.
Orthogonal invariance will give the measure-preserving transformations
used in Lemma~\ref{lem:rotation}.

\begin{definition}[Invariant reference measures and admissible input laws]
\label{def:classes}
Let $O(p)=\{Q\in\R^{p\times p}:Q^\top Q=I_p\}$ denote the orthogonal group.
We define the class of orthogonally invariant Radon measures by
\begin{equation}\label{eq:references}
    \InvariantRefs
    =
    \{\lambda:\lambda\text{ is a Radon measure on }\R^p,\ 
    Q_\#\lambda=\lambda\text{ for every }Q\in O(p)\}.
\end{equation}
The corresponding class of admissible probability laws for the predictor
$X$ is defined by
\begin{equation}\label{eq:laws}
    \Kclass
    =
    \{\mu\in\mathcal P(\R^p):
    \mu\ll\lambda\text{ for some }\lambda\in\InvariantRefs\}.
\end{equation}
Here $\mathcal P(\R^p)$ denotes the set of Borel probability measures
on $\R^p$, and $T_\#\alpha(A)=\alpha(T^{-1}(A))$ denotes the pushforward
of a measure $\alpha$ under a measurable map $T$.
A predictor $X$ is called admissible if $\Law(X)\in\Kclass$.
\end{definition}

For $\mu\in\Kclass$, choose $\lambda\in\InvariantRefs$ with $\mu\ll\lambda$. The measure $\mu$ is finite and $\lambda$ is sigma-finite by the compact-ball exhaustion above. Thus both satisfy the sigma-finiteness hypotheses of the Radon--Nikodym theorem \cite[Theorem~3.8]{folland1999}, which yields
\begin{equation}\label{eq:density}
 \mu(dx)=\rho(x)\lambda(dx),\qquad
 \rho\ge0,\qquad \rho\in L^1(\lambda),\qquad \int\rho\,d\lambda=1.
\end{equation}
We choose a nonnegative Borel version of $\rho$ that is finite everywhere,
modifying it on a $\lambda$-null set if necessary.

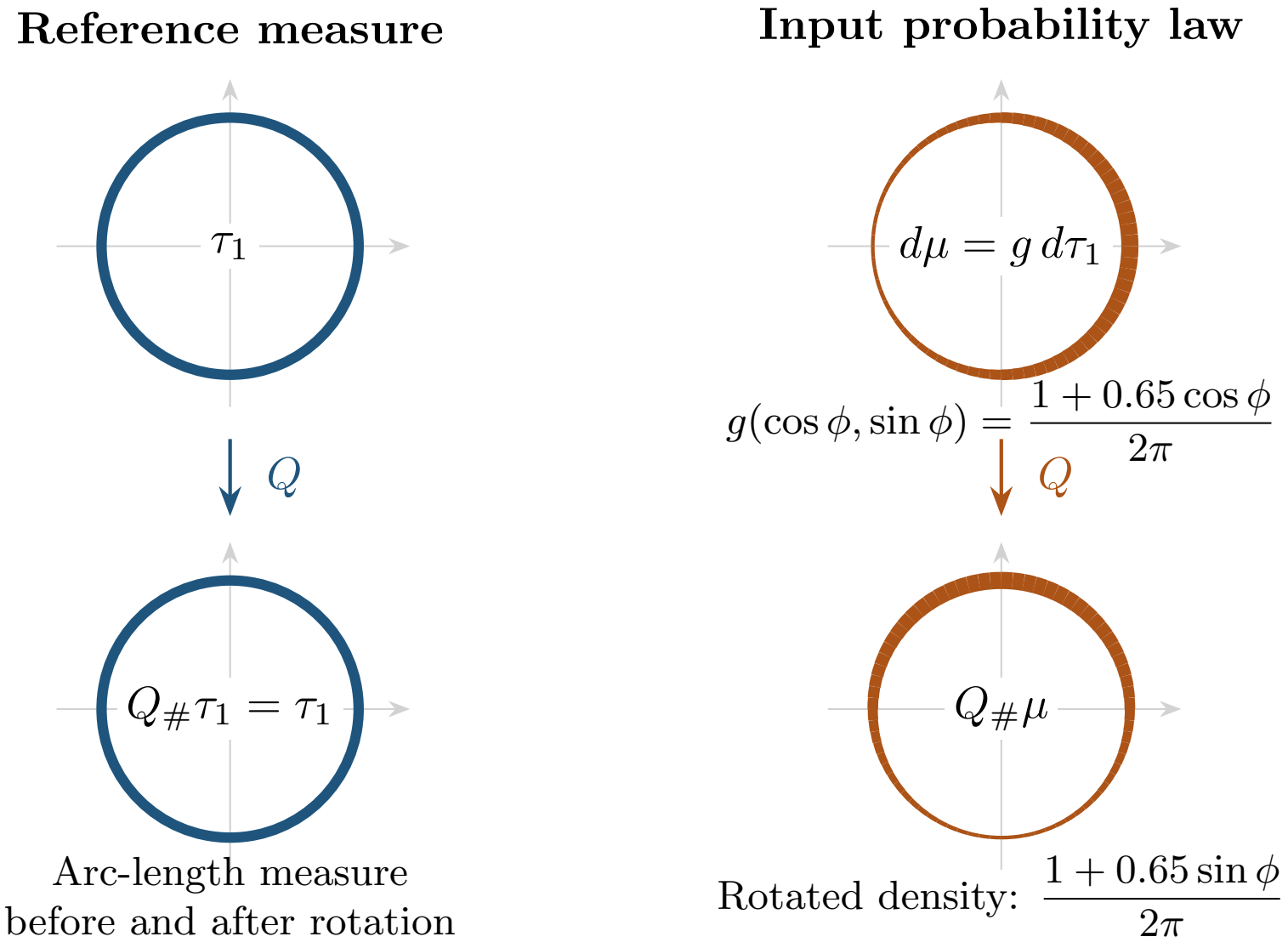
\begin{figure}[H]
\centering
\begin{tikzpicture}[>=Stealth,font=\small]
\foreach \x/\title in {-3/Reference measure,3/Input probability law}{
 \node[font=\small\bfseries] at (\x,1.7) {\title};
 \foreach \y in {0,-3.6}{
  \draw[gray!35,->] (\x-1.35,\y)--(\x+1.4,\y);
  \draw[gray!35,->] (\x,\y-1.25)--(\x,\y+1.3);
 }
}
\draw[refblue,line width=2.3pt] (-3,0) circle (1);
\draw[refblue,line width=2.3pt] (-3,-3.6) circle (1);
\node[fill=white,inner sep=2pt] at (-3,0) {$\tau_1$};
\node[fill=white,inner sep=2pt] at (-3,-3.6) {$Q_\#\tau_1=\tau_1$};
\foreach \a in {0,5,...,355}{
 \pgfmathsetmacro{\lw}{2.3*(1+0.65*cos(\a+2.5))}
 \draw[laworange,line width=\lw pt] (3,0)++(\a:1) arc (\a:{\a+5}:1);
 \pgfmathsetmacro{\lw}{2.3*(1+0.65*sin(\a+2.5))}
 \draw[laworange,line width=\lw pt] (3,-3.6)++(\a:1) arc (\a:{\a+5}:1);
}
\node[fill=white,inner sep=2pt] at (3,0) {$d\mu=g\,d\tau_1$};
\node[fill=white,inner sep=2pt] at (3,-3.6) {$Q_\#\mu$};
\draw[->,thick,refblue] (-3,-1.5)--(-3,-2.1) node[midway,right=4pt] {$Q$};
\draw[->,thick,laworange] (3,-1.5)--(3,-2.1) node[midway,right=4pt] {$Q$};
\node[font=\footnotesize] at (3,-1.35) {$g(\cos\phi,\sin\phi)=\dfrac{1+0.65\cos\phi}{2\pi}$};
\node[font=\footnotesize] at (3,-5.05) {Rotated density: $\dfrac{1+0.65\sin\phi}{2\pi}$};
\node[font=\footnotesize,align=center] at (-3,-5.05) {Arc-length measure\\before and after rotation};
\end{tikzpicture}
\caption{An invariant reference measure and the probability law it dominates.
On the left, $\tau_1$ is arc-length measure on the unit circle, with total
mass $2\pi$. The counterclockwise rotation $Q$ through $\pi/2$ preserves it:
$Q_\#\tau_1=\tau_1$. On the right, $\mu$ has density
$g(\cos\phi,\sin\phi)=(1+0.65\cos\phi)/(2\pi)$ relative to $\tau_1$.
After rotation, its density is $g(Q^{-1}x)=(1+0.65\sin\phi)/(2\pi)$ at
$x=(\cos\phi,\sin\phi)$. The varying line thickness represents the density
of the probability law with respect to arc-length measure; its maximum
moves from the positive $x_1$-direction to the positive $x_2$-direction.
}
\label{fig:reference}
\end{figure}

The density $\rho$ determines the distribution of probability mass relative
to $\lambda$. It may favor particular directions or regions, even though
$\lambda$ is invariant under every orthogonal transformation.
Figure~\ref{fig:reference} illustrates this distinction on the unit circle;
Example~\ref{ex:sphere} gives the corresponding construction on spheres of
arbitrary radius.

For a full-column-rank matrix $B\in\R^{p\times k}$, let
$\G_B=\sigma(B^\top X)$. Any other basis matrix of $\range(B)$ has the form
$BA$ for an invertible matrix $A\in\R^{k\times k}$. Since
$(BA)^\top X=A^\top B^\top X$ and the inverse transformation is Borel,
$\G_{BA}=\G_B$. We may consequently write $\G_S$ for this sigma-algebra
when $S=\range(B)$. Let $L^2(\G_S)$ denote the closed subspace of $L^2(\PP)$ consisting
of equivalence classes that admit a $\G_S$-measurable representative. We define
\begin{equation}\label{eq:criterion}
 \Pi_S U=\E[U\mid\G_S],\qquad
 \V_{U,k}(S)=\|(I-\Pi_S)U\|_2^2,\qquad U\in L^2(\PP),
\end{equation}
where $I$ denotes the
identity operator on $L^2(\PP)$.

For any Borel function $g:\R^p\to\R$ with $g(X)\in L^2(\PP)$,
we use $\V_{g,k}(S)$ as shorthand for $\V_{g(X),k}(S)$.
In particular, for the deterministic response $f(X)$, 
\begin{equation}\label{eq:det-floor}
 \V_{f,k}(S)=\E\left|f(X)-\E[f(X)\mid B^\top X]\right|^2
            =\E[\Var(f(X)\mid B^\top X)].
\end{equation}
The operator $\Pi_S$ is the orthogonal projection of $L^2(\PP)$
onto $L^2(\G_S)$ \cite[Theorem~4.1.15]{durrett2019}.
Both $\Pi_S$ and $I-\Pi_S$ are contractions.
This Hilbert-space projection is distinct from the Euclidean
projector $P_S$ introduced in Section~\ref{sec:geometry}.

\begin{proposition}[Prediction risk and sufficient representations]\label{prop:risk}
Let $B\in\R^{p\times k}$ have full column rank. For any Borel $h:\R^k\to\R$ with $h(B^\top X)\in L^2$,
\begin{equation}\label{eq:risk}
 \E|f(X)-h(B^\top X)|^2
 =\V_{f,k}(S)+\E|\Pi_S f(X)-h(B^\top X)|^2,
 \qquad S=\range(B).
\end{equation}
Consequently, $\V_{f,k}(S)$ is the minimum prediction risk over these $h$, and
\begin{equation}\label{eq:zero}
 \V_{f,k}(S)=0
 \quad\Longleftrightarrow\quad
 f(X)=h(B^\top X)\ \PP\text{-a.s. for some Borel }h.
\end{equation}
\end{proposition}
\begin{proof}
Decompose the prediction error into
\[
 f(X)-h(B^\top X)
 =(f(X)-\Pi_S f(X))+(\Pi_S f(X)-h(B^\top X)).
\]
The second term belongs to $L^2(\G_S)$, while the first is
orthogonal to this subspace. Expanding the squared norm therefore
gives \eqref{eq:risk}.

By the Doob--Dynkin lemma \cite[Lemma~5]{taraldsen2018},
there exists a Borel function $h_B:\R^k\to\R$ such that
\[
    \Pi_S f(X)=h_B(B^\top X)
    \qquad \PP\text{-a.s.}
\]
Since $\Pi_S f(X)\in L^2(\PP)$, the function $h_B$ is an admissible
predictor in \eqref{eq:risk}. Substituting $h=h_B$ makes the second
term on the right-hand side of \eqref{eq:risk} vanish. Hence
$\V_{f,k}(S)$ is the minimum prediction risk.

If $\V_{f,k}(S)=0$, then
\[
    \E|f(X)-\Pi_S f(X)|^2=0.
\]
It follows that
\[
    f(X)=\Pi_S f(X)=h_B(B^\top X)
    \qquad \PP\text{-a.s.}
\]
Conversely, if $f(X)=h(B^\top X)$ almost surely for some Borel
function $h$, then $f(X)$ admits a $\G_S$-measurable representative.
Consequently,
\[
    \Pi_S f(X)=f(X)
    \qquad \PP\text{-a.s.},
\]
and $\V_{f,k}(S)=0$. This proves \eqref{eq:zero}.
\end{proof}
We call $S$ a \emph{sufficient linear representation space for $f(X)$}
if $\V_{f,k}(S)=0$, or equivalently, if there exists a Borel function
$h:\R^k\to\R$ such that
\[
    f(X)=h(B^\top X)
    \qquad \PP\text{-a.s.},
\]
where $B$ is a basis matrix for $S$.
A representation of dimension zero means that $f(X)$ is almost surely
constant. Measurability and factorization are understood up to almost-sure equality; conditional expectations may always be chosen measurable with respect to the original generated sigma-algebra before its completion.

\section{Geometry of observation spaces}\label{sec:geometry}
The Grassmannian $\Gr(k,p)$ consists of the $k$-dimensional linear subspaces of $\R^p$. A full-column-rank basis matrix represents each such subspace, so
\[
 \Gr(k,p)=\{\range(B):B\in\R^{p\times k},\ \rank(B)=k\}.
\]
Every subspace also admits an orthonormal basis. Writing
\[
 \operatorname{St}(k,p)=\{B\in\R^{p\times k}:B^\top B=I_k\}
\]
for the Stiefel manifold of orthonormal $k$-frames in $\R^p$, we therefore have
\[
 \Gr(k,p)=\{\range(B):B\in\operatorname{St}(k,p)\}.
\]
The basis matrix is not unique: for every invertible $A\in\R^{k\times k}$,
\[
 \range(BA)=\range(B).
\]
The subspace itself can instead be identified with its Euclidean orthogonal projector. For any full-column-rank basis matrix $B$, this is
\begin{equation}\label{eq:projector}
 P_S=B(B^\top B)^{-1}B^\top,\qquad S=\range(B).
\end{equation}
The formula follows because the matrix on the right is symmetric, idempotent,
and has range $S$. It is independent of the chosen basis. For a real matrix
$A\in\R^{m\times d}$, we use the operator norm induced by the Euclidean
norms. The standard projector metric is
\begin{equation}\label{eq:metric}
    d_{\Gr}(S,S_1)=\|P_S-P_{S_1}\|_{\op},
    \qquad
    \|A\|_{\op}:=\sup_{\|x\|_{\R^d}=1}\|Ax\|_{\R^m}.
\end{equation}
The projector description and equivalent Grassmannian metrics are developed in \cite[Sections~2.5 and~4.3]{edelman1998}.

\begin{proposition}[Compactness]\label{prop:compact}
The metric space $(\Gr(k,p),d_{\Gr})$ is compact.
\end{proposition}

\begin{proof}
We identify each subspace $S\in\Gr(k,p)$ with its orthogonal projector $P_S$.
By the spectral theorem, every real symmetric matrix $P$ admits an
orthogonal diagonalization
\[
    P=Q\Lambda Q^\top,
    \qquad
    \Lambda=\operatorname{diag}(\zeta_1,\ldots,\zeta_p),
\]
where $Q\in O(p)$ and $\zeta_1,\ldots,\zeta_p$ are the eigenvalues
of $P$, counted with multiplicity.

If, in addition, $P^2=P$, then
\[
    Q\Lambda^2Q^\top=Q\Lambda Q^\top.
\]
Multiplying this identity by $Q^\top$ from the left and by $Q$ from
the right gives
\[
    \Lambda^2=\Lambda.
\]
Consequently, every eigenvalue satisfies
\[
    \zeta_i^2=\zeta_i,
    \qquad i=1,\ldots,p,
\]
and hence $\zeta_i\in\{0,1\}$.

Thus a symmetric idempotent matrix $P$ is the orthogonal projector
onto the subspace $\ker(P-I_p)$, which coincides with $\range(P)$.
Its rank is equal to the number of nonzero eigenvalues, while its
trace is given by
\[
    \tr P=\sum_{i=1}^p\zeta_i.
\]
Since every eigenvalue is either zero or one, we obtain
\[
    \rank(P)=\tr P.
\]
Consequently, the orthogonal projectors onto $k$-dimensional
subspaces are exactly the matrices in
\[
    \mathcal P_k
    =
    \{P\in\R^{p\times p}:
      P^\top=P,\;
      P^2=P,\;
      \tr P=k\}.
\]

Conversely, if \(P\in\mathcal P_k\), then the preceding spectral description
shows that \(P\) is the orthogonal projector onto its range and that
\(\dim(\operatorname{range}(P))=\rank(P)=k\). Hence the map
\[
    S\longmapsto P_S
\]
identifies \(\Gr(k,p)\) with \(\mathcal P_k\).

It remains to show that \(\mathcal P_k\) is compact. The conditions
\[
    P^\top=P,\qquad P^2=P,\qquad \tr P=k
\]
are given by continuous equations in the matrix entries. Therefore
\(\mathcal P_k\) is a closed subset of the finite-dimensional vector space
\(\R^{p\times p}\).

Moreover, every \(P\in\mathcal P_k\) has eigenvalues only in
\(\{0,1\}\). Hence
\[
    \|P\|_{\op}\le 1
\]
(and in fact \(\|P\|_{\op}=1\) when \(k\ge 1\)). Thus
\(\mathcal P_k\) is bounded. Since a closed and bounded subset of a
finite-dimensional normed vector space is compact, \(\mathcal P_k\) is
compact.

Finally, under the identification \(S\mapsto P_S\), the Grassmannian metric
is
\[
    d_{\Gr}(S,S_{1})=\|P_{S}-P_{S_{1}}\|_{\op},
\]
which is exactly the metric induced on \(\mathcal P_k\) by the operator norm.
Therefore \((\Gr(k,p),d_{\Gr})\) is compact.
\end{proof}

\begin{lemma}[Aligned orthogonal frames]\label{lem:frames}
Let $1\le k<p$ and suppose
\[
S_n\xrightarrow[n\to\infty]{}S
\qquad\text{in }\Gr(k,p).
\]
Given orthonormal basis matrices $B$ for $S$ and $C$ for $S^\perp$, there exist orthonormal basis matrices $B_n$ for $S_n$ and $C_n$ for $S_n^\perp$ such that
\begin{equation}\label{eq:frames}
Q_n=(B_n,C_n)\xrightarrow[n\to\infty]{}Q=(B,C)
\quad\text{in }O(p).
\end{equation}
\end{lemma}

\begin{proof}
Write
\[
P_n=P_{S_n},
\qquad
P=P_S.
\]
Since convergence in $\Gr(k,p)$ is measured by the projector metric,
\[
\|P_n-P\|_{\op}\to0.
\]
We first construct an orthonormal basis of $S_n$ that converges to the prescribed basis $B$ of $S$.

The columns of $B$ lie in $S$, so $PB=B$. Hence
\[
B^\top P B=B^\top B=I_k,
\]
because the columns of $B$ are orthonormal. Therefore
\[
G_n:=B^\top P_nB
\longrightarrow
B^\top PB=I_k.
\]
Each $G_n$ is symmetric and positive semidefinite. For every $v\in\R^k$,
\[
    v^\top G_n v
    =\|v\|^2+v^\top(G_n-I_k)v
    \ge (1-\|G_n-I_k\|_{\op})\|v\|^2.
\]
Since $\|G_n-I_k\|_{\op}\to0$, this lower bound is strictly positive for
every nonzero $v$ and all sufficiently large $n$. Thus $G_n$ is positive
definite and $G_n^{-1/2}$ is well defined.

The matrix $P_nB$ is obtained by projecting the fixed basis $B$ onto the nearby subspace
$S_n$. These projected columns need not be orthonormal. We therefore
orthonormalize them by setting
\[
B_n=P_nB\,G_n^{-1/2}.
\]
Because $P_n$ is an orthogonal projector, $P_n^\top=P_n$ and $P_n^2=P_n$. Consequently,
\[
\begin{aligned}
B_n^\top B_n
&=
G_n^{-1/2}B^\top P_n^\top P_nB\,G_n^{-1/2} \\
&=
G_n^{-1/2}B^\top P_nB\,G_n^{-1/2} \\
&=
G_n^{-1/2}G_nG_n^{-1/2}
=
I_k.
\end{aligned}
\]
Thus the columns of $B_n$ are orthonormal and lie in
$\range(P_n)=S_n$. In particular, they are linearly independent. Since
$\dim S_n=k$ and $B_n$ has exactly $k$ columns, they form an orthonormal
basis of $S_n$.

Let $\zeta_{n,1},\ldots,\zeta_{n,k}$ be the eigenvalues of $G_n$.
Since $G_n$ is symmetric,
\[
    \max_{1\le i\le k}|\zeta_{n,i}-1|
    =
    \|G_n-I_k\|_{\op}
    \longrightarrow0.
\]
For all sufficiently large $n$, these eigenvalues are positive.
The spectral theorem therefore gives
\[
    \|G_n^{-1/2}-I_k\|_{\op}
    =
    \max_{1\le i\le k}
    |\zeta_{n,i}^{-1/2}-1|
    \longrightarrow0,
\]
by continuity of the scalar function $t\mapsto t^{-1/2}$ on
$(0,\infty)$.

Moreover,
\[
P_nB\to PB=B.
\]
It follows that
\[
B_n=P_nB\,G_n^{-1/2}\to B.
\]

We apply the same construction to the orthogonal complements. Since $C$ is an orthonormal
basis matrix for $S^\perp$,
\[
(I_p-P)C=C.
\]
Also,
\[
I_p-P_n\to I_p-P,
\]
so the matrices
\[
H_n:=C^\top(I_p-P_n)C
\]
converge to $I_{p-k}$ and are positive definite for all sufficiently large $n$. Define
\[
C_n
=
(I_p-P_n)C\,H_n^{-1/2}.
\]
Exactly the same argument shows that the columns of $C_n$ form an orthonormal basis of
$S_n^\perp$ and that
\[
C_n\to C.
\]

For sufficiently large $n$, the columns of $B_n$ and $C_n$ are orthonormal within their
respective blocks, and the two blocks are mutually orthogonal because
\[
S_n\perp S_n^\perp.
\]
Hence the $p\times p$ matrix
\[
Q_n=(B_n,C_n)
\]
has orthonormal columns and therefore belongs to $O(p)$. Since $B_n\to B$ and $C_n\to C$,
\[
Q_n\to(B,C)=Q.
\]

The construction above is needed only for all sufficiently large $n$. For the finitely many
remaining indices, choose arbitrary orthonormal bases of $S_n$ and $S_n^\perp$; this does not
affect the convergence. Thus \eqref{eq:frames} holds.
\end{proof}

Lemma~\ref{lem:frames} allows us to study convergence of observation
spaces through convergence of their associated orthogonal coordinate
systems. In the next section, we use this construction to compare the
probability laws of the corresponding observations and their conditional
means.

For $k=p$, the Grassmannian consists of a single point,
$\Gr(p,p)=\{\R^p\}$. Since $B^\top$ is a Borel bijection with Borel inverse
for any invertible $B\in\R^{p\times p}$,
\[
    \sigma(B^\top X)=\sigma(X).
\]
Observing $B^\top X$ is then equivalent to observing $X$ itself, and the
deterministic information floor is $\V_{f,p}(\R^p)=0$.

\section{Invariant actions and stability of finite measures}\label{sec:measures}
Orthogonal invariance of $\lambda$ makes composition with an orthogonal
transformation an $L^1(\lambda)$-isometry. To establish continuity of this
composition, we first consider continuous compactly supported functions
and then use their density in $L^1(\lambda)$.

\begin{lemma}[Isometry and strong $L^1$ continuity under orthogonal transformations]
\label{lem:rotation}
Let $\lambda\in\InvariantRefs$ and $g\in L^1(\lambda)$. For every $Q\in O(p)$,
\begin{equation}\label{eq:isometry}
    \|g\circ Q\|_{L^1(\lambda)}
    =
    \|g\|_{L^1(\lambda)}.
\end{equation}
If $Q_n,Q\in O(p)$ and
\[
    \|Q_n-Q\|_{\op}\xrightarrow[n\to\infty]{}0,
\]
then
\begin{equation}\label{eq:rotation}
    \|g\circ Q_n-g\circ Q\|_{L^1(\lambda)}
    \xrightarrow[n\to\infty]{}0.
\end{equation}
\end{lemma}

\begin{proof}
We first prove the isometry. Since $g$ is an $L^1(\lambda)$-equivalence
class, choose a Borel representative. Then $g\circ Q$ is Borel and
\[
    \|g\circ Q\|_{L^1(\lambda)}
    =
    \int_{\R^p}|g(Qx)|\,d\lambda(x).
\]
For every nonnegative Borel function $\varphi$, the definition of pushforward
gives
\[
    \int_{\R^p}\varphi(Qx)\,d\lambda(x)
    =
    \int_{\R^p}\varphi(y)\,d(Q_\#\lambda)(y).
\]
For indicator functions this is precisely the definition of $Q_\#\lambda$;
linearity extends the identity to nonnegative simple functions, and monotone
convergence gives it for arbitrary nonnegative Borel functions. Applying the
identity to $\varphi=|g|$ and using the invariance $Q_\#\lambda=\lambda$,
we obtain
\[
    \|g\circ Q\|_{L^1(\lambda)}
    =
    \int_{\R^p}|g(y)|\,d\lambda(y)
    =
    \|g\|_{L^1(\lambda)}.
\]
This proves \eqref{eq:isometry}.

The same identity also shows that composition is well defined on
$L^1(\lambda)$-equivalence classes. Indeed, if $g_1=g_2$
$\lambda$-almost everywhere, then
\[
    \|g_1\circ Q-g_2\circ Q\|_{L^1(\lambda)}
    =
    \|(g_1-g_2)\circ Q\|_{L^1(\lambda)}
    =
    \|g_1-g_2\|_{L^1(\lambda)}
    =
    0.
\]

We now prove the continuity statement. The idea is to approximate $g$ by a
continuous compactly supported function. For such a function, convergence of
the matrices gives uniform convergence after composition on the compact set
where the functions can be nonzero.

Fix $\epsilon>0$. Since $\lambda$ is Radon on $\R^p$,
$C_c(\R^p)$ is dense in $L^1(\lambda)$
\cite[Proposition~7.9]{folland1999}. Choose $a\in C_c(\R^p)$ such that
\[
    \|g-a\|_{L^1(\lambda)}
    <
    \frac{\epsilon}{4}.
\]
Choose $R>0$ such that
\[
    \operatorname{supp}(a)\subseteq\overline{\Ball}(0,R).
\]
Because $Q_n$ and $Q$ are orthogonal,
\[
    \|Q_nx\|=\|Qx\|=\|x\|.
\]
Hence, if $\|x\|>R$, both $Q_nx$ and $Qx$ lie outside
$\operatorname{supp}(a)$, and therefore
\[
    a(Q_nx)=a(Qx)=0.
\]
Thus every difference $a\circ Q_n-a\circ Q$ vanishes outside the same
compact ball $\overline{\Ball}(0,R)$. It remains to control these differences
uniformly on that ball.

For $\|x\|\le R$,
\[
    \|Q_nx-Qx\|
    =
    \|(Q_n-Q)x\|
    \le
    \|Q_n-Q\|_{\op}\|x\|
    \le
    R\|Q_n-Q\|_{\op}.
\]
Since $\|Q_n-Q\|_{\op}\to0$, the right-hand side tends to zero uniformly
over $\|x\|\le R$.

The function $a$ is uniformly continuous on the compact set
$\overline{\Ball}(0,R)$. Thus, for every $\epsilon_0>0$, there exists $\delta>0$
such that
\[
    u,v\in\overline{\Ball}(0,R),
    \qquad
    \|u-v\|<\delta
    \quad\Longrightarrow\quad
    |a(u)-a(v)|<\epsilon_0.
\]
Choose $N_{\epsilon_{0}}$ so that
\[
    R\|Q_n-Q\|_{\op}<\delta
    \qquad\text{for all }n\ge N_{\epsilon_0}.
\]
For such $n$, the preceding estimate applies simultaneously to every
$x\in\overline{\Ball}(0,R)$ and gives
\[
    \sup_{\|x\|\le R}
    |a(Q_nx)-a(Qx)|
    \le \epsilon_0.
\]
Since $\epsilon_0>0$ is arbitrary,
\[
    \sup_{\|x\|\le R}
    |a(Q_nx)-a(Qx)|
    \xrightarrow[n\to\infty]{}0.
\]

Because $\lambda$ is finite on compact sets,
\[
    \lambda(\overline{\Ball}(0,R))<\infty.
\]
Therefore the preceding uniform convergence implies
\begin{align*}
    \|a\circ Q_n-a\circ Q\|_{L^1(\lambda)}
    &=
    \int_{\overline{\Ball}(0,R)}
        |a(Q_nx)-a(Qx)|\,d\lambda(x)\\
    &\le
    \lambda(\overline{\Ball}(0,R))
    \sup_{\|x\|\le R}|a(Q_nx)-a(Qx)|
    \xrightarrow[n\to\infty]{}0.
\end{align*}

We can now return from the approximating function $a$ to $g$. By the
triangle inequality and the isometry \eqref{eq:isometry},
\begin{align*}
    \|g\circ Q_n-g\circ Q\|_{L^1(\lambda)}
    &\le
    \|(g-a)\circ Q_n\|_{L^1(\lambda)}
    +
    \|a\circ Q_n-a\circ Q\|_{L^1(\lambda)}\\
    &\qquad
    +
    \|(a-g)\circ Q\|_{L^1(\lambda)}\\
    &=
    2\|g-a\|_{L^1(\lambda)}
    +
    \|a\circ Q_n-a\circ Q\|_{L^1(\lambda)}.
\end{align*}
The first term is less than $\epsilon/2$. By the convergence just proved,
the second term is also less than $\epsilon/2$ for all sufficiently large
$n$. Hence
\[
    \|g\circ Q_n-g\circ Q\|_{L^1(\lambda)}
    <
    \epsilon
\]
for all sufficiently large $n$. Since $\epsilon>0$ was arbitrary,
\eqref{eq:rotation} follows.
\end{proof}

The two properties of the reference measure play different roles in the
proof. Its Radon property provides the compactly supported approximation
and finite mass on the common compact ball, while invariance preserves
the $L^1(\lambda)$ approximation error under composition.

\begin{corollary}[Lebesgue specialization]\label{cor:lebesgue-rotation}
Let $g\in L^1(\R^p)$, where $L^1(\R^p)$ is taken with respect to
$p$-dimensional Lebesgue measure $\lambda_p$. For every $Q\in O(p)$,
\[
    \|g\circ Q\|_{L^1(\R^p)}
    =
    \|g\|_{L^1(\R^p)}.
\]
If $Q_n,Q\in O(p)$ and
\[
    \|Q_n-Q\|_{\op}\xrightarrow[n\to\infty]{}0,
\]
then
\[
    \|g\circ Q_n-g\circ Q\|_{L^1(\R^p)}
    \xrightarrow[n\to\infty]{}0.
\]
\end{corollary}

\begin{proof}
It is enough to verify that Lebesgue measure belongs to
$\InvariantRefs$. Lebesgue measure is Radon on $\R^p$. Moreover, if
$Q\in O(p)$, then
\[
    Q^\top Q=I_p
    \qquad\Longrightarrow\qquad
    (\det Q)^2=1,
\]
so $|\det Q|=1$.

For every nonnegative Lebesgue-measurable function $\varphi$, the linear
change-of-variables formula \cite[Theorem~2.44]{folland1999}, with
$y=Qx$, gives
\[
    \int_{\R^p}\varphi(Qx)\,dx
    =
    \int_{\R^p}\varphi(y)\,|\det Q^{-1}|\,dy.
\]
Since $|\det Q^{-1}|=1$,
\[
    \int_{\R^p}\varphi(Qx)\,dx
    =
    \int_{\R^p}\varphi(y)\,dy.
\]
Taking $\varphi=\mathbf 1_A$ for a Borel set $A$ yields
\[
    Q_\#\lambda_p=\lambda_p.
\]
Thus $\lambda_p$ is an orthogonally invariant Radon measure, and both
assertions follow directly from Lemma~\ref{lem:rotation}.
\end{proof}

For Lebesgue measure, invariance follows from the change-of-variables
formula and $|\det Q|=1$. The argument of Lemma~\ref{lem:rotation} applies
more generally to invariant Radon measures, including spherical surface
measures, singular radial references, and their locally finite mixtures.
In each case, the same $L^1$ continuity follows from the approximation
property and orthogonal invariance.

For a finite signed Borel measure $\alpha$ on a Euclidean space $E$, we use
the total-variation norm
\begin{equation}\label{eq:tv}
    \|\alpha\|_{\TV}
    =
    |\alpha|(E)
    =
    \sup_{\substack{\psi:E\to\R\ \mathrm{Borel}\\
                    |\psi(x)|\le 1\ \forall x}}
    \left|\int_E \psi\,d\alpha\right|.
\end{equation}
For a difference of two probability measures, this normalization is twice
the convention
\[
    \sup_A |\mu_1(A)-\mu_2(A)|.
\]
If $\alpha=g\lambda$, then
\[
    \|\alpha\|_{\TV}
    =
    \int_E |g|\,d\lambda.
\]
These are the standard variation identities for finite signed measures
\cite[Theorem~3.4 and Section~3.1, Exercises~3 and~6]{folland1999}.

For a Borel map $T:E\to F$ between Euclidean spaces and a finite signed
Borel measure $\alpha$ on $E$, total variation satisfies
\begin{equation}\label{eq:push-contraction}
    \|T_\#\alpha\|_{\TV}\le\|\alpha\|_{\TV}.
\end{equation}
Indeed, every Borel function $\psi:F\to\R$ with $|\psi|\le1$ satisfies
\[
    \left|\int_F\psi\,d(T_\#\alpha)\right|
    =\left|\int_E(\psi\circ T)\,d\alpha\right|
    \le\|\alpha\|_{\TV},
\]
since $|\psi\circ T|\le1$. Taking the supremum over $\psi$ proves the
estimate. We use it below when projecting the transformed measures onto their
first $k$ coordinates.

For a given observation $B_n^\top X$, consider its probability law
$\nu_n=\Law(B_n^\top X)$ and the signed measure defined, for Borel sets
$A\subseteq\R^k$, by
\[
    \xi_n(A)=\E[f(X)\mathbf 1_{\{B_n^\top X\in A\}}].
\]
The first measure gives the probability of events determined by the
observation, and the second integrates the response over the same events.
The conditional mean can be recovered from their Radon--Nikodym derivative:
if $h_n=d\xi_n/d\nu_n$, then $h_n(B_n^\top X)$ is a version of
$\E[f(X)\mid B_n^\top X]$. The following proposition establishes total-variation convergence of these two measures using the aligned orthogonal
frames of Lemma~\ref{lem:frames}.

\begin{proposition}[Projected probability and response measures]
\label{prop:projected}
Let $1\le k<p$, let $\mu=\Law(X)\in\Kclass$, and let $f:\R^p\to\R$
be Borel. Suppose
\[
    |f(X)|\le M
    \qquad \PP\text{-a.s.}
\]
for some $M<\infty$. Define the finite signed measure
\begin{equation}\label{eq:eta}
    \eta_f(A)
    =
    \int_A f\,d\mu,
    \qquad
    A\in\mathcal B(\R^p).
\end{equation}
Let $S_n\to S$ in $\Gr(k,p)$, and choose aligned orthogonal frames
\[
    Q_n=(B_n,C_n)\longrightarrow Q=(B,C)
\]
as in Lemma~\ref{lem:frames}, with
$\range(B_n)=S_n$ and $\range(B)=S$. With
\[
    \pi_k(x_1,\ldots,x_p)
    =
    (x_1,\ldots,x_k),
\]
define
\begin{align}
    \mu_n
    &=
    (Q_n^\top)_\#\mu,
    &
    \mu_Q
    &=
    (Q^\top)_\#\mu,
    &
    \eta_n
    &=
    (Q_n^\top)_\#\eta_f,
    &
    \eta_Q
    &=
    (Q^\top)_\#\eta_f,
    \label{eq:rotated-measures}
    \\
    \nu_n
    &=
    (\pi_k)_\#\mu_n,
    &
    \nu
    &=
    (\pi_k)_\#\mu_Q,
    &
    \xi_n
    &=
    (\pi_k)_\#\eta_n,
    &
    \xi
    &=
    (\pi_k)_\#\eta_Q.
    \label{eq:projected-measures}
\end{align}

Then
\[
    \nu_n=\Law(B_n^\top X),
    \qquad
    \nu=\Law(B^\top X),
\]
and
\begin{equation}\label{eq:measure-convergence}
    \|\nu_n-\nu\|_{\TV}
    \xrightarrow[n\to\infty]{}0,
    \qquad
    \|\xi_n-\xi\|_{\TV}
    \xrightarrow[n\to\infty]{}0.
\end{equation}

Moreover,
\[
    \xi_n\ll\nu_n,
    \qquad
    \xi\ll\nu.
\]
Their Radon--Nikodym derivatives admit Borel versions $h_n$ and $h$
such that
\[
    |h_n(z)|\le M,
    \qquad
    |h(z)|\le M
    \qquad
    \text{for every }z\in\R^k,
\]
and
\begin{equation}\label{eq:conditional-rn}
    h_n(B_n^\top X)
    =
    \Pi_{S_n}f(X),
    \qquad
    h(B^\top X)
    =
    \Pi_S f(X)
    \quad
    \PP\text{-a.s.}
\end{equation}
\end{proposition}

\begin{proof}
The proof has two parts. We first show that the transformed probability and response measures converge in total variation and then pass this convergence
to the observed coordinates. We then identify the Radon--Nikodym derivative
of the projected response measure with the corresponding conditional mean.

Choose $\lambda\in\InvariantRefs$ such that $\mu\ll\lambda$, and write
\[
    d\mu=\rho\,d\lambda
\]
as in \eqref{eq:density}. Since
\[
    \int_{\R^p}\rho\,d\lambda=1
\]
and $|f(X)|\le M$ almost surely, both $\rho$ and $f\rho$ belong to
$L^1(\lambda)$. Indeed,
\[
    \int_{\R^p}|f\rho|\,d\lambda
    =
    \int_{\R^p}|f|\,d\mu
    =
    \E|f(X)|
    \le M.
\]
Thus $\eta_f$ is a finite signed measure.

We first describe the transformed measures relative to the same invariant
reference measure $\lambda$. For any bounded Borel function
$\psi:\R^p\to\R$,
\[
\begin{aligned}
    \int_{\R^p}\psi\,d\mu_n
    &=
    \int_{\R^p}\psi(Q_n^\top x)\rho(x)\,d\lambda(x).
\end{aligned}
\]
Because $Q_n$ is orthogonal, $x=Q_nu$ is equivalent to
$u=Q_n^\top x$. Since $\lambda$ is invariant under $Q_n$,
\[
\begin{aligned}
    \int_{\R^p}\psi(Q_n^\top x)\rho(x)\,d\lambda(x)
    &=
    \int_{\R^p}\psi(u)\rho(Q_nu)\,d\lambda(u).
\end{aligned}
\]
Hence
\[
    d\mu_n
    =
    (\rho\circ Q_n)\,d\lambda.
\]
Applying the same argument to the signed density $f\rho$ gives
\[
    d\eta_n
    =
    ((f\rho)\circ Q_n)\,d\lambda.
\]
Similarly,
\[
    d\mu_Q
    =
    (\rho\circ Q)\,d\lambda,
    \qquad
    d\eta_Q
    =
    ((f\rho)\circ Q)\,d\lambda.
\]

By the total-variation identity for signed densities stated after
\eqref{eq:tv} and Lemma~\ref{lem:rotation},
\begin{align*}
    \|\mu_n-\mu_Q\|_{\TV}
    &=
    \|\rho\circ Q_n-\rho\circ Q\|_{L^1(\lambda)}
    \xrightarrow[n\to\infty]{}0,
    \\
    \|\eta_n-\eta_Q\|_{\TV}
    &=
    \|(f\rho)\circ Q_n-(f\rho)\circ Q\|_{L^1(\lambda)}
    \xrightarrow[n\to\infty]{}0.
\end{align*}

The observed-coordinate measures are obtained by pushing these measures
forward under $\pi_k$. Since pushforward cannot increase total variation,
\eqref{eq:push-contraction} gives
\[
    \|\nu_n-\nu\|_{\TV}
    \le
    \|\mu_n-\mu_Q\|_{\TV},
    \qquad
    \|\xi_n-\xi\|_{\TV}
    \le
    \|\eta_n-\eta_Q\|_{\TV}.
\]
Hence
\[
    \|\nu_n-\nu\|_{\TV}\to0,
    \qquad
    \|\xi_n-\xi\|_{\TV}\to0,
\]
which proves \eqref{eq:measure-convergence}.

We next identify the projected probability measures. Since
\[
    Q_n=(B_n,C_n),
\]
we have
\[
    \pi_k Q_n^\top x
    =
    B_n^\top x.
\]
Therefore, for every Borel set $A\subseteq\R^k$,
\begin{align*}
    \nu_n(A)
    &=
    \mu_n(\pi_k^{-1}(A))
    \\
    &=
    \mu\{x:B_n^\top x\in A\}
    \\
    &=
    \PP(B_n^\top X\in A).
\end{align*}
Thus
\[
    \nu_n=\Law(B_n^\top X).
\]
The same argument with $Q=(B,C)$ gives
\[
    \nu=\Law(B^\top X).
\]

We now turn to the response-weighted measures. Fix $n$ and write
\[
    Z_n=B_n^\top X.
\]
From the definitions of $\eta_n$ and $\xi_n$, for every Borel set
$A\subseteq\R^k$,
\begin{equation}\label{eq:weighted-observation}
\begin{aligned}
    \xi_n(A)
    &=
    \int_{\{x:B_n^\top x\in A\}} f(x)\,d\mu(x)
    \\
    &=
    \E\!\left[
        f(X)\mathbf 1_{\{Z_n\in A\}}
    \right].
\end{aligned}
\end{equation}
Thus $\xi_n$ records the response associated with events determined by the
reduced observation $Z_n$.

Since $|f(X)|\le M$ almost surely,
\[
\begin{aligned}
    |\xi_n(A)|
    &\le
    \E\!\left[
        |f(X)|\mathbf 1_{\{Z_n\in A\}}
    \right]
    \\
    &\le
    M\nu_n(A).
\end{aligned}
\]
The same domination holds for the total variation measure. Indeed, if
\[
    A=\bigsqcup_{j=1}^J A_j
\]
is a finite Borel partition, then
\[
    \sum_{j=1}^J|\xi_n(A_j)|
    \le
    M\sum_{j=1}^J\nu_n(A_j)
    =
    M\nu_n(A).
\]
Taking the supremum over all finite Borel partitions of $A$ gives
\begin{equation}\label{eq:response-domination}
    |\xi_n|(A)
    \le
    M\nu_n(A).
\end{equation}
In particular,
\[
    \nu_n(A)=0
    \quad\Longrightarrow\quad
    |\xi_n|(A)=0,
\]
and therefore
\[
    \xi_n\ll\nu_n.
\]

Since $\xi_n\ll\nu_n$ and both measures are finite, the Radon--Nikodym
theorem for signed measures \cite[Theorem~3.8]{folland1999} gives an
integrable Borel function $\widetilde h_n$, unique $\nu_n$-almost
everywhere, such that
\begin{equation}\label{eq:rn-integral}
    \xi_n(A)
    =
    \int_A\widetilde h_n(z)\,d\nu_n(z)
\end{equation}
for every Borel set $A\subseteq\R^k$.

We next choose a version of this derivative that is bounded everywhere by
$M$. By the variation identity for a signed density and
\eqref{eq:response-domination},
\[
    \int_A|\widetilde h_n|\,d\nu_n
    =
    |\xi_n|(A)
    \le
    M\nu_n(A)
\]
for every Borel $A\subseteq\R^k$.

For each positive integer $j$, let
\[
    E_{n,j}
    =
    \{z\in\R^k:|\widetilde h_n(z)|>M+1/j\}.
\]
Then
\[
    (M+1/j)\nu_n(E_{n,j})
    \le
    \int_{E_{n,j}}|\widetilde h_n|\,d\nu_n
    \le
    M\nu_n(E_{n,j}),
\]
which forces
\[
    \nu_n(E_{n,j})=0.
\]
Hence
\[
    N_n
    :=
    \{z\in\R^k:|\widetilde h_n(z)|>M\}
    =
    \bigcup_{j\ge1}E_{n,j}
\]
is a Borel $\nu_n$-null set. Define
\[
    h_n(z)
    =
    \begin{cases}
        \widetilde h_n(z), & z\notin N_n,\\
        0,                 & z\in N_n.
    \end{cases}
\]
Then $h_n$ is Borel and satisfies
\[
    |h_n(z)|\le M
    \qquad
    \text{for every }z\in\R^k.
\]
Since $h_n=\widetilde h_n$ $\nu_n$-almost everywhere,
\eqref{eq:rn-integral} remains valid. Moreover,
\[
    \PP(Z_n\in N_n)
    =
    \nu_n(N_n)
    =
    0,
\]
and hence
\[
    h_n(Z_n)=\widetilde h_n(Z_n)\qquad\PP\text{-a.s.}
\]

It remains to identify $h_n(Z_n)$ with the conditional expectation of
$f(X)$ given the reduced observation. The random variable $h_n(Z_n)$ is $\sigma(Z_n)$-measurable.
It is also integrable, since
\[
    \E|h_n(Z_n)|
    =
    \int_{\R^k}|h_n(z)|\,d\nu_n(z)
    \le M.
\]

For every Borel set $A\subseteq\R^k$,
\begin{align*}
    \E\!\left[
        h_n(Z_n)\mathbf 1_{\{Z_n\in A\}}
    \right]
    &=
    \int_A h_n(z)\,d\nu_n(z)
    \\
    &=
    \xi_n(A)
    \\
    &=
    \E\!\left[
        f(X)\mathbf 1_{\{Z_n\in A\}}
    \right],
\end{align*}
where the last equality follows from
\eqref{eq:weighted-observation}.

The events of the form
\[
    \{Z_n\in A\},
    \qquad
    A\in\mathcal B(\R^k),
\]
are precisely the events in
\[
    \sigma(Z_n)
    =
    \G_{S_n}.
\]
Thus $h_n(Z_n)$ is $\G_{S_n}$-measurable and has the same integrals as $f(X)$
over every event in $\G_{S_n}$. These are exactly the defining properties
of the conditional expectation
\cite[Section~4.1, pp.~205--207]{durrett2019}. Therefore
\[
    h_n(B_n^\top X)
    =
    \E[f(X)\mid\G_{S_n}]
    =
    \Pi_{S_n}f(X)
    \qquad
    \PP\text{-a.s.}
\]

Finally, set
\[
    Z=B^\top X.
\]
The same argument gives
\[
    \nu=\Law(Z),
    \qquad
    \xi(A)
    =
    \E\!\left[
        f(X)\mathbf 1_{\{Z\in A\}}
    \right].
\]
Hence $\xi\ll\nu$, and there exists a Borel version
\[
    h=\frac{d\xi}{d\nu}
\]
satisfying
\[
    |h(z)|\le M
    \qquad
    \text{for every }z\in\R^k,
\]
together with
\[
    h(B^\top X)
    =
    \E[f(X)\mid\G_S]
    =
    \Pi_S f(X)
    \qquad
    \PP\text{-a.s.}
\]
This proves all assertions.
\end{proof}

Proposition~\ref{prop:projected} establishes convergence of both
$\nu_n$ and $\xi_n$ in total variation. To prove continuity of the
prediction criterion, we also need convergence of
\[
    \int_{\R^k}h_n^2\,d\nu_n,
    \qquad
    h_n=\frac{d\xi_n}{d\nu_n}.
\]
Since both the derivative $h_n$ and the measure $\nu_n$ vary with $n$,
it is convenient to express this integral directly in terms of
$\nu_n$ and $\xi_n$. The following variational identity provides
such a representation.

\begin{lemma}[Quadratic energy: variational representation and stability]
\label{lem:energy}
Fix $0\le M<\infty$. Let $\nu$ be a finite nonnegative Borel measure on
$\R^k$, and let $\xi\ll\nu$ be a finite signed Borel measure with
Radon--Nikodym derivative
\[
    h=\frac{d\xi}{d\nu}
\]
satisfying $|h|\le M$ $\nu$-almost everywhere. Define
\[
    \mathcal F_M
    =
    \left\{
        \varphi:\R^k\to\R:
        \varphi \text{ is Borel and }
        |\varphi(z)|\le M
        \text{ for every }z
    \right\}.
\]
Then
\begin{equation}\label{eq:variational}
    \mathcal E(\nu,\xi)
    :=
    \int_{\R^k} h^2\,d\nu
    =
    \sup_{\varphi\in\mathcal F_M}
    \left(
        2\int_{\R^k}\varphi\,d\xi
        -
        \int_{\R^k}\varphi^2\,d\nu
    \right).
\end{equation}

If $(\nu_i,\xi_i)$, $i=1,2$, satisfy the same assumptions with the same
bound $M$, then
\begin{equation}\label{eq:energy-stability}
    \left|
        \mathcal E(\nu_1,\xi_1)
        -
        \mathcal E(\nu_2,\xi_2)
    \right|
    \le
    2M\|\xi_1-\xi_2\|_{\TV}
    +
    M^2\|\nu_1-\nu_2\|_{\TV}.
\end{equation}
\end{lemma}

\begin{proof}
The variational formula follows from the elementary identity
\[
    2th-t^2
    =
    h^2-(t-h)^2,
    \qquad t,h\in\R.
\]
Let $\varphi\in\mathcal F_M$. Since $\xi=h\nu$,
\begin{align*}
    2\int_{\R^k}\varphi\,d\xi
    -
    \int_{\R^k}\varphi^2\,d\nu
    &=
    \int_{\R^k}
        \bigl(2\varphi h-\varphi^2\bigr)\,d\nu
    \\
    &=
    \int_{\R^k}h^2\,d\nu
    -
    \int_{\R^k}(\varphi-h)^2\,d\nu
    \\
    &\le
    \int_{\R^k}h^2\,d\nu.
\end{align*}
Thus every admissible test function gives a value no larger than
$\mathcal E(\nu,\xi)$.

Since $|h|\le M$ $\nu$-almost everywhere, we may modify a Borel version of
$h$ on a $\nu$-null set so that
\[
    |h(z)|\le M
    \qquad\text{for every }z\in\R^k.
\]
With this choice, $h\in\mathcal F_M$. Taking $\varphi=h$ makes the second
integral above vanish, and hence equality is attained. This proves
\eqref{eq:variational}.

The important point for the stability estimate is that the same class
$\mathcal F_M$ is used for every measure pair satisfying the bound $M$.

For $i=1,2$, write
\[
    F_i(\varphi)
    :=
    2\int_{\R^k}\varphi\,d\xi_i
    -
    \int_{\R^k}\varphi^2\,d\nu_i,
    \qquad
    \varphi\in\mathcal F_M.
\]
Then, for every $\varphi\in\mathcal F_M$,
\begin{align*}
    |F_1(\varphi)-F_2(\varphi)|
    &\le
    2\left|
        \int_{\R^k}\varphi\,d(\xi_1-\xi_2)
    \right|
    +
    \left|
        \int_{\R^k}\varphi^2\,d(\nu_1-\nu_2)
    \right|
    \\
    &\le
    2M\|\xi_1-\xi_2\|_{\TV}
    +
    M^2\|\nu_1-\nu_2\|_{\TV}.
\end{align*}
Set
\[
    \Delta_M
    :=
    2M\|\xi_1-\xi_2\|_{\TV}
    +
    M^2\|\nu_1-\nu_2\|_{\TV}.
\]
The preceding inequality gives
\[
    F_1(\varphi)\le F_2(\varphi)+\Delta_M
    \qquad
    \text{for every }\varphi\in\mathcal F_M.
\]
Taking the supremum over $\varphi$ and using
\eqref{eq:variational},
\[
    \mathcal E(\nu_1,\xi_1)
    \le
    \mathcal E(\nu_2,\xi_2)+\Delta_M.
\]
Interchanging the two pairs gives
\[
    \mathcal E(\nu_2,\xi_2)
    \le
    \mathcal E(\nu_1,\xi_1)+\Delta_M.
\]
Combining the two inequalities proves
\eqref{eq:energy-stability}.
\end{proof}

These results will be used in the next section to establish continuity of the information floor, first for bounded responses and then for arbitrary square-integrable responses.

\section{Continuity for deterministic responses}\label{sec:continuity}

For a fixed response \(f(X)\), the dependence of the information floor on the observation space enters entirely through the corresponding conditional mean. Since \(\Pi_S\) is the orthogonal projection of \(L^2(\PP)\) onto the subspace of \(\G_S\)-measurable random variables, the Pythagorean identity gives
\begin{equation}\label{eq:energy-floor}
    \V_{f,k}(S)
    =
    \|f(X)\|_2^2-\|\Pi_S f(X)\|_2^2.
\end{equation}
The first term is independent of \(S\). Thus continuity of the information floor reduces to continuity of the conditional-mean energy \(\|\Pi_S f(X)\|_2^2\). For bounded responses, Proposition~\ref{prop:projected} and
Lemma~\ref{lem:energy} establish the required convergence of these
squared norms.

\begin{theorem}[Continuity for bounded responses]\label{thm:bounded}
Let \(\Law(X)\in\Kclass\), and let \(f:\R^p\to\R\) be Borel with
\[
    |f(X)|\le M
    \qquad
    \PP\text{-a.s.}
\]
for some \(M<\infty\). Then, for every \(1\le k\le p\), the map
\[
    S\longmapsto \V_{f,k}(S)
\]
is continuous on \(\Gr(k,p)\).
\end{theorem}

\begin{proof}
For $k=p$, the Grassmannian is a singleton, and the information floor
is zero by the observation at the end of Section~\ref{sec:geometry}.
The criterion is therefore continuous in this case.

Suppose now that \(k<p\), and let
\[
    S_n\longrightarrow S
    \qquad\text{in }\Gr(k,p).
\]
By Lemma~\ref{lem:frames}, we may choose aligned orthogonal frames
\[
    Q_n=(B_n,C_n)\longrightarrow Q=(B,C).
\]
Let \(\nu_n,\xi_n,\nu,\xi\) and their bounded Radon--Nikodym derivatives \(h_n,h\) be the measures and functions constructed in Proposition~\ref{prop:projected}. That proposition gives
\[
    h_n(B_n^\top X)=\Pi_{S_n}f(X),
    \qquad
    h(B^\top X)=\Pi_Sf(X)
    \quad
    \PP\text{-a.s.},
\]
and
\[
    \nu_n=\Law(B_n^\top X),
    \qquad
    \nu=\Law(B^\top X).
\]
Consequently,
\[
\begin{aligned}
    \|\Pi_{S_n}f(X)\|_2^2
    &=
    \E\!\left[h_n(B_n^\top X)^2\right]
    =
    \int_{\R^k}h_n^2\,d\nu_n
    =
    \mathcal E(\nu_n,\xi_n),\\
    \|\Pi_Sf(X)\|_2^2
    &=
    \E\!\left[h(B^\top X)^2\right]
    =
    \int_{\R^k}h^2\,d\nu
    =
    \mathcal E(\nu,\xi).
\end{aligned}
\]

Using \eqref{eq:energy-floor} and the stability estimate
\eqref{eq:energy-stability}, we therefore obtain
\begin{align*}
    |\V_{f,k}(S_n)-\V_{f,k}(S)|
    &=
    |\mathcal E(\nu_n,\xi_n)-\mathcal E(\nu,\xi)|\\
    &\le
    2M\|\xi_n-\xi\|_{\TV}
    +
    M^2\|\nu_n-\nu\|_{\TV}.
\end{align*}
Proposition~\ref{prop:projected} shows that both total-variation terms
tend to zero. More explicitly, writing $\mu=\Law(X)$, choose
$\lambda\in\InvariantRefs$ with $\mu\ll\lambda$ and
$\rho=d\mu/d\lambda$ as in the proof of that proposition. Its pushforward
estimates give
\begin{align*}
    \|\xi_n-\xi\|_{\TV}
    &\le
    \|(f\rho)\circ Q_n-(f\rho)\circ Q\|_{L^1(\lambda)},\\
    \|\nu_n-\nu\|_{\TV}
    &\le
    \|\rho\circ Q_n-\rho\circ Q\|_{L^1(\lambda)},
\end{align*}
and both right-hand sides converge to zero by
Lemma~\ref{lem:rotation}. Hence
\[
    \V_{f,k}(S_n)\longrightarrow\V_{f,k}(S).
\]

Thus the criterion is sequentially continuous. Since
\(\Gr(k,p)\) is a metric space, sequential continuity is equivalent to continuity.
\end{proof}

The boundedness assumption in Theorem~\ref{thm:bounded} is used to place all conditional-mean profiles in the same uniformly bounded class \(\mathcal F_M\) when applying Lemma~\ref{lem:energy}. To extend the result to an arbitrary square-integrable response, we approximate the response by bounded truncations. For this purpose, we need to know that changing the response slightly in \(L^2\) changes the information floor by a small amount \emph{uniformly} over all observation spaces.

\begin{lemma}[Uniform stability under response perturbations]\label{lem:perturbation}
Let \(U,W\in L^2(\PP)\). Then, for every \(1\le k\le p\),
\begin{equation}\label{eq:perturbation}
    \sup_{S\in\Gr(k,p)}
    |\V_{U,k}(S)-\V_{W,k}(S)|
    \le
    (\|U\|_2+\|W\|_2)\|U-W\|_2.
\end{equation}
The bound holds for every law of \(X\).
\end{lemma}

\begin{proof}
For \(S\in\Gr(k,p)\), set
\[
    T_S=I-\Pi_S.
\]
Since \(\Pi_S\) is an orthogonal projection in \(L^2(\PP)\), so is \(T_S\), and in particular
\[
    \|T_SU\|_2\le\|U\|_2
    \qquad
    \text{for every }U\in L^2(\PP).
\]
By definition,
\[
    \V_{U,k}(S)=\|T_SU\|_2^2,
    \qquad
    \V_{W,k}(S)=\|T_SW\|_2^2.
\]
The difference-of-squares identity in the real Hilbert space \(L^2(\PP)\) gives
\[
\begin{aligned}
    \V_{U,k}(S)-\V_{W,k}(S)
    &=
    \|T_SU\|_2^2-\|T_SW\|_2^2\\
    &=
    \langle T_S(U-W),T_S(U+W)\rangle.
\end{aligned}
\]
Therefore, by the Cauchy--Schwarz inequality and the contraction property of \(T_S\),
\begin{align*}
    |\V_{U,k}(S)-\V_{W,k}(S)|
    &\le
    \|T_S(U-W)\|_2\,
    \|T_S(U+W)\|_2\\
    &\le
    \|U-W\|_2\,\|U+W\|_2\\
    &\le
    (\|U\|_2+\|W\|_2)\|U-W\|_2.
\end{align*}
The right-hand side does not depend on \(S\). Taking the supremum over
\(S\in\Gr(k,p)\) proves \eqref{eq:perturbation}.
\end{proof}

We can now remove the boundedness assumption. The preceding lemma ensures that bounded truncations approximate the information floor uniformly over the entire Grassmannian, rather than only at each fixed observation space.

\begin{theorem}[Continuity for square-integrable responses under invariant Radon domination]
\label{thm:continuity}
Let \(X:\Omega\to\R^p\) be measurable with
\(\Law(X)\in\Kclass\), and let \(f:\R^p\to\R\) be Borel with
\(f(X)\in L^2(\PP)\). Then, for every \(1\le k\le p\),
\begin{equation}\label{eq:main-continuity}
    S_n\xrightarrow[n\to\infty]{}S
    \text{ in }\Gr(k,p)
    \quad\Longrightarrow\quad
    \V_{f,k}(S_n)
    \xrightarrow[n\to\infty]{}
    \V_{f,k}(S).
\end{equation}
In particular, \(\V_{f,k}\) is continuous on \(\Gr(k,p)\).
\end{theorem}

\begin{proof}
For \(M>0\), define the Borel truncation
\[
    f_M(x)
    =
    \max\{-M,\min\{f(x),M\}\}.
\]
Then
\[
    f_M(x)\longrightarrow f(x)
    \qquad
    \text{as }M\to\infty
\]
for every \(x\), and
\[
    |f(x)-f_M(x)|^2
    \le
    |f(x)|^2.
\]
Since \(f(X)\in L^2(\PP)\), dominated convergence gives
\[
    \|f(X)-f_M(X)\|_2
    \xrightarrow[M\to\infty]{}0.
\]
Moreover,
\[
    |f_M(X)|\le |f(X)|
\]
almost surely, so
\[
    \|f_M(X)\|_2\le\|f(X)\|_2.
\]

Applying Lemma~\ref{lem:perturbation} to \(f(X)\) and \(f_M(X)\) therefore gives
\begin{align}
    \sup_{S\in\Gr(k,p)}
    |\V_{f,k}(S)-\V_{f_M,k}(S)|
    &\le
    \bigl(\|f(X)\|_2+\|f_M(X)\|_2\bigr)
    \|f(X)-f_M(X)\|_2 \notag\\
    &\le
    2\|f(X)\|_2\,
    \|f(X)-f_M(X)\|_2
    \xrightarrow[M\to\infty]{}0.
    \label{eq:uniform-truncation}
\end{align}
Thus the information floors associated with the truncated responses converge uniformly to the information floor of \(f\).

For every fixed \(M\), the response \(f_M(X)\) is bounded, so
Theorem~\ref{thm:bounded} implies that
\[
    S\longmapsto\V_{f_M,k}(S)
\]
is continuous.

Let now \(S_n\to S\) in \(\Gr(k,p)\), and fix \(\epsilon>0\).
By \eqref{eq:uniform-truncation}, we can choose \(M\) sufficiently large that
\[
    \sup_{\widetilde S\in\Gr(k,p)}
    |\V_{f,k}(\widetilde S)-\V_{f_M,k}(\widetilde S)|
    <
    \frac{\epsilon}{3}.
\]
Keep this value of \(M\) fixed. Continuity of \(\V_{f_M,k}\) then gives an
\(N\) such that
\[
    |\V_{f_M,k}(S_n)-\V_{f_M,k}(S)|
    <
    \frac{\epsilon}{3}
    \qquad
    \text{for every }n\ge N.
\]
For such \(n\),
\begin{align*}
    |\V_{f,k}(S_n)-\V_{f,k}(S)|
    &\le
    |\V_{f,k}(S_n)-\V_{f_M,k}(S_n)|\\
    &\quad+
    |\V_{f_M,k}(S_n)-\V_{f_M,k}(S)|\\
    &\quad+
    |\V_{f_M,k}(S)-\V_{f,k}(S)|\\
    &<
    \epsilon.
\end{align*}
This proves \eqref{eq:main-continuity}.

The uniformity in \eqref{eq:uniform-truncation} is what allows the truncation level \(M\) to be chosen once, independently of \(n\), and then held fixed while \(S_n\) approaches \(S\).
\end{proof}

For every admissible predictor $X$, Theorem~\ref{thm:continuity} establishes continuity for every Borel function $f$ satisfying
$f(X)\in L^2(\PP)$. Examples~\ref{ex:sphere}--\ref{ex:origin}
verify the distributional assumption for several singular and
mixed-dimensional laws, while Examples~\ref{ex:worked-circle} and
\ref{ex:worked-mixed} give explicit calculations of the information floor.

\section{Attainment and sufficient linear representations}
\label{sec:attainment}

We now turn from continuity of the information floor to existence of an optimal
observation space. For fixed $k$, define
\begin{equation}\label{eq:minimizers}
    V_{f,k}^{\inf}
    =
    \inf_{S\in\Gr(k,p)}\V_{f,k}(S),
    \qquad
    \mathfrak M_{f,k}
    =
    \left\{
        S\in\Gr(k,p):
        \V_{f,k}(S)=V_{f,k}^{\inf}
    \right\}.
\end{equation}
More generally, for any Borel function $g:\R^p\to\R$ with
$g(X)\in L^2(\PP)$, we use $V_{g,k}^{\inf}$ and
$\mathfrak M_{g,k}$ to denote the corresponding infimum
and minimizer set of $\V_{g,k}$.
Theorem~\ref{thm:continuity} shows that the criterion is continuous, while
Proposition~\ref{prop:compact} gives compactness of the Grassmannian. These two
facts ensure that the infimum in \eqref{eq:minimizers} is attained.

\begin{theorem}[Attainment of the deterministic information floor]
\label{thm:attainment}
Let $\Law(X)\in\Kclass$, let $f:\R^p\to\R$ be Borel with
$f(X)\in L^2(\PP)$, and fix $1\le k\le p$. Then there exists
$S_\star\in\Gr(k,p)$ such that
\begin{equation}\label{eq:attainment}
    \V_{f,k}(S_\star)
    =
    V_{f,k}^{\inf}.
\end{equation}
Moreover, the minimizer set $\mathfrak M_{f,k}$ is nonempty and compact.
Equivalently, when the problem is parametrized by full-column-rank matrices
$B\in\R^{p\times k}$, the infimum is attained by any basis matrix of a
minimizing subspace.
\end{theorem}

\begin{proof}
For every $S\in\Gr(k,p)$,
\[
    0
    \le
    \V_{f,k}(S)
    \le
    \|f(X)\|_2^2,
\]
so $V_{f,k}^{\inf}$ is a finite real number. Choose a minimizing sequence
$(S_n)$ satisfying
\[
    V_{f,k}^{\inf}
    \le
    \V_{f,k}(S_n)
    <
    V_{f,k}^{\inf}+\frac1n.
\]
By compactness of $\Gr(k,p)$, there is a subsequence
$(S_{n_j})$ and a subspace $S_\star\in\Gr(k,p)$ such that
\[
    S_{n_j}\longrightarrow S_\star.
\]
The continuity established in Theorem~\ref{thm:continuity} then gives
\[
    \V_{f,k}(S_\star)
    =
    \lim_{j\to\infty}\V_{f,k}(S_{n_j})
    =
    V_{f,k}^{\inf}.
\]
Thus $S_\star$ is a minimizer, and $\mathfrak M_{f,k}$ is nonempty.

Since $\V_{f,k}$ is continuous,
\[
    \mathfrak M_{f,k}
    =
    \V_{f,k}^{-1}\bigl(\{V_{f,k}^{\inf}\}\bigr)
\]
is closed. The Grassmannian is compact, so every closed subset of it is
compact. Hence $\mathfrak M_{f,k}$ is compact.

Finally, every $S\in\Gr(k,p)$ admits a full-column-rank basis matrix
$B\in\R^{p\times k}$ with $\range(B)=S$, and the criterion depends only on
the subspace $\range(B)$, not on the particular basis chosen for it.
Therefore attainment on the Grassmannian is equivalent to attainment in the
matrix parametrization.
\end{proof}

The importance of attainment is particularly clear when the optimal value is
zero. A zero infimum by itself would only provide a sequence of observation
spaces along which the prediction error becomes arbitrarily small. Once the
minimum is attained, there is a fixed subspace on which the residual
prediction error vanishes exactly. Proposition~\ref{prop:risk} then turns this
zero residual into a measurable factorization of the response.

\begin{corollary}[Zero minimum and sufficient linear representations]
\label{cor:sufficiency}
Under the assumptions of Theorem~\ref{thm:attainment}, the following
statements are equivalent:
\begin{enumerate}
    \item $V_{f,k}^{\inf}=0$;

    \item there exist $B_\star\in\R^{p\times k}$ with
    $\rank(B_\star)=k$ and a Borel function
    $h_\star:\R^k\to\R$ such that
    \[
        f(X)=h_\star(B_\star^\top X)
        \qquad
        \PP\text{-a.s.};
    \]

    \item $f(X)$ admits a sufficient linear representation of dimension at
    most $k$.
\end{enumerate}
When these conditions hold, $\mathfrak M_{f,k}$ consists exactly of the
sufficient $k$-dimensional observation spaces.
\end{corollary}

\begin{proof}
Assume first that
\[
    V_{f,k}^{\inf}=0.
\]
By Theorem~\ref{thm:attainment}, there exists
$S_\star\in\Gr(k,p)$ such that
\[
    \V_{f,k}(S_\star)=0.
\]
Choose a full-column-rank basis matrix $B_\star$ for $S_\star$.
Proposition~\ref{prop:risk} then gives a Borel function
$h_\star:\R^k\to\R$ satisfying
\[
    f(X)
    =
    h_\star(B_\star^\top X)
    \qquad
    \PP\text{-a.s.}
\]
This proves the second statement, and the second statement is already a
sufficient linear representation of dimension $k$, hence of dimension at
most $k$. Thus $(1)\Rightarrow(2)\Rightarrow(3)$.

Conversely, suppose that $f(X)$ admits a sufficient linear representation
on a subspace $\widetilde S$ of dimension $l\le k$. If $l\ge1$, let
$D\in\R^{p\times l}$ be an orthonormal basis matrix for $\widetilde S$.
Extend its columns, if necessary, to an orthonormal $k$-frame
$B\in\R^{p\times k}$. The first $l$ columns of $B$ are those of $D$, so
$D^\top X$ is obtained from $B^\top X$ by keeping its first $l$ coordinates.
Consequently,
\[
    \sigma(D^\top X)\subseteq\sigma(B^\top X).
\]
By sufficiency of $\widetilde S$, the response $f(X)$ has a version that is
measurable with respect to $\sigma(D^\top X)$. This version is also
measurable with respect to $\sigma(B^\top X)$.
Proposition~\ref{prop:risk} therefore gives
\[
    \V_{f,k}(\range(B))=0.
\]
Since the criterion is nonnegative, $V_{f,k}^{\inf}=0$.

If $l=0$, then $f(X)$ is almost surely constant and thus has a constant
version measurable with respect to every observation sigma-algebra. Hence
\[
    \V_{f,k}(S)=0\qquad\text{for every }S\in\Gr(k,p),
\]
so again $V_{f,k}^{\inf}=0$. This proves $(3)\Rightarrow(1)$.

Finally, when $V_{f,k}^{\inf}=0$, a subspace
$S\in\Gr(k,p)$ belongs to $\mathfrak M_{f,k}$ exactly when
\[
    \V_{f,k}(S)=0.
\]
By Proposition~\ref{prop:risk}, this is equivalent to $S$ being a sufficient
$k$-dimensional observation space for $f(X)$. Hence
$\mathfrak M_{f,k}$ is precisely the set of sufficient
$k$-dimensional spaces.
\end{proof}

\section{Random responses and irreducible noise}
\label{sec:noise}

The preceding sections concern the prediction of a deterministic response
$f(X)$. For a general response $Y\in L^2(\PP)$, the best mean-square
predictor based on the full input is $\E[Y\mid X]$. Even this predictor
may leave a positive prediction error. A reduced linear observation can
introduce a further error by retaining only part of the information needed
to recover the conditional mean. This distinction underlies
conditional-mean dimension reduction \cite{cookli2002,xia2002}.

We first make this separation explicit through the additive representation
\begin{equation}\label{eq:noise-model}
    Y=f(X)+\varepsilon,
    \qquad
    Y\in L^2(\PP),
    \qquad
    f:\R^p\to\R \text{ Borel},
    \qquad
    \varepsilon\in L^1(\PP),
    \qquad
    \E[\varepsilon\mid X]=0.
\end{equation}
The assumption $\E[\varepsilon\mid X]=0$ expresses the mean-zero property
of the residual conditional on the full predictor. Since $Y\in L^2(\PP)
\subseteq L^1(\PP)$ and $\varepsilon\in L^1(\PP)$,
\[
    f(X)=Y-\varepsilon\in L^1(\PP).
\]
The response $f(X)$ is $\sigma(X)$-measurable, so conditioning
\eqref{eq:noise-model} on $X$ gives
\[
    \E[Y\mid X]
    =
    f(X)+\E[\varepsilon\mid X]
    =
    f(X).
\]
Conditional Jensen's inequality
\cite[Theorem~4.1.10]{durrett2019} therefore yields
\begin{equation}\label{eq:noise-integrability}
    \E|f(X)|^2
    =
    \E|\E[Y\mid X]|^2
    \le
    \E\!\left[\E(|Y|^2\mid X)\right]
    =
    \E|Y|^2
    <
    \infty.
\end{equation}
Thus $f(X)\in L^2(\PP)$. It follows that
\[
    \E|\varepsilon|^2
    =
    \E|Y-f(X)|^2
    \le
    2\E|Y|^2+2\E|f(X)|^2
    <
    \infty,
\]
so $\varepsilon\in L^2(\PP)$ as well. The conditional variance of
$\varepsilon$ may depend on $X$.

For an observation space $S\in\Gr(k,p)$, define
\begin{equation}\label{eq:noisy-criterion}
    \V_{Y,k}(S)
    =
    \|Y-\Pi_SY\|_2^2,
    \qquad
    V_{\mathrm{noise}}
    =
    \E[\Var(Y\mid X)].
\end{equation}
The quantity $V_{\mathrm{noise}}$ is the smallest mean-square prediction
error achievable when the full input $X$ is observed. A reduced
observation introduces an additional error if it does not preserve the
conditional mean $f(X)=\E[Y\mid X]$. Accordingly, a sufficient representation
for the conditional mean is an observation $B^\top X$ for which
\[
    f(X)=h(B^\top X)\qquad\PP\text{-a.s.}
\]
for some Borel function $h$, as in conditional-mean dimension reduction
\cite[model~(1.1)]{xia2002}. The following proposition separates the
irreducible prediction error from the error due to reducing the input.

\begin{proposition}[Noise decomposition of the prediction error]
\label{prop:noise}
Under \eqref{eq:noise-model}, for every $S\in\Gr(k,p)$,
\begin{equation}\label{eq:noise-decomposition}
    \Pi_SY=\Pi_Sf(X),
    \qquad
    \V_{Y,k}(S)
    =
    V_{\mathrm{noise}}+\V_{f,k}(S),
    \qquad
    V_{\mathrm{noise}}
    =
    \E[\varepsilon^2].
\end{equation}
\end{proposition}

\begin{proof}
Because $\G_S\subseteq\sigma(X)$, the tower property
\cite[Theorem~4.1.13]{durrett2019} gives
\[
    \Pi_SY
    =
    \E[Y\mid\G_S]
    =
    \E\!\left[\E[Y\mid X]\mid\G_S\right].
\]
Since $\E[Y\mid X]=f(X)$ under \eqref{eq:noise-model},
\[
    \Pi_SY
    =
    \E[f(X)\mid\G_S]
    =
    \Pi_Sf(X).
\]

Now write
\[
    R_S
    =
    f(X)-\Pi_Sf(X).
\]
The random variable $R_S$ is square integrable and
$\sigma(X)$-measurable. Since $\varepsilon\in L^2(\PP)$,
Cauchy--Schwarz gives
\[
    \E|\varepsilon R_S|
    \le
    \|\varepsilon\|_2\|R_S\|_2
    <
    \infty.
\]
By the pull-out property of conditional expectation
\cite[Theorem~4.1.14]{durrett2019} and $\E[\varepsilon\mid X]=0$,
\[
\begin{aligned}
    \E[\varepsilon R_S]
    &=
    \E\!\left[
        \E[\varepsilon R_S\mid X]
    \right]\\
    &=
    \E\!\left[
        R_S\,\E[\varepsilon\mid X]
    \right]
    =
    0.
\end{aligned}
\]
Thus the representation error $R_S$ is orthogonal to the residual
$\varepsilon$.

Since
\[
    Y-\Pi_SY
    =
    \varepsilon+R_S,
\]
the Pythagorean identity gives
\[
\begin{aligned}
    \V_{Y,k}(S)
    &=
    \E|\varepsilon+R_S|^2\\
    &=
    \E[\varepsilon^2]
    +
    \E[R_S^2]\\
    &=
    \E[\varepsilon^2]
    +
    \V_{f,k}(S).
\end{aligned}
\]

Finally,
\[
    \varepsilon
    =
    Y-\E[Y\mid X],
\]
so
\[
    \Var(Y\mid X)
    =
    \E[\varepsilon^2\mid X]
    \qquad
    \PP\text{-a.s.}
\]
Taking expectations yields
\[
    V_{\mathrm{noise}}
    =
    \E[\Var(Y\mid X)]
    =
    \E[\varepsilon^2].
\]
This proves \eqref{eq:noise-decomposition}.
\end{proof}

Since $V_{\mathrm{noise}}$ is independent of $S$, the dependence of
$\V_{Y,k}(S)$ on the observation space is entirely determined by
the conditional mean $f(X)=\E[Y\mid X]$. For admissible predictors,
continuity of the criterion for random responses therefore follows
from Theorem~\ref{thm:continuity}.

\begin{theorem}[Continuity for random responses]
\label{thm:noisy-continuity}
Let $\Law(X)\in\Kclass$, suppose \eqref{eq:noise-model} holds, and fix
$1\le k\le p$. Then
\[
    S\longmapsto\V_{Y,k}(S)
\]
is continuous on $\Gr(k,p)$.
\end{theorem}

\begin{proof}
As shown above,
\[
    f(X)=\E[Y\mid X]\in L^2(\PP).
\]
Theorem~\ref{thm:continuity} therefore implies that
$S\mapsto\V_{f,k}(S)$ is continuous. By
Proposition~\ref{prop:noise},
\[
    \V_{Y,k}(S)
    =
    V_{\mathrm{noise}}+\V_{f,k}(S),
\]
where $V_{\mathrm{noise}}$ is a finite constant independent of $S$.
Hence $\V_{Y,k}$ is continuous.
\end{proof}

Define
\[
    V_{Y,k}^{\inf}
    =
    \inf_{S\in\Gr(k,p)}\V_{Y,k}(S)
\]
and
\[
    \mathfrak M_{Y,k}
    =
    \left\{
        S\in\Gr(k,p):
        \V_{Y,k}(S)=V_{Y,k}^{\inf}
    \right\}.
\]
Because the noise term is the same for every observation space, it shifts
all criterion values by the same amount. It therefore adds $V_{\mathrm{noise}}$ to the minimum value without changing the minimizer set.

\begin{theorem}[Attainment and the irreducible-noise benchmark]
\label{thm:noisy-attainment}
Let $\Law(X)\in\Kclass$, suppose \eqref{eq:noise-model} holds, and fix
$1\le k\le p$. Then
\begin{equation}\label{eq:noisy-argmin}
    V_{Y,k}^{\inf}
    =
    V_{\mathrm{noise}}+V_{f,k}^{\inf},
    \qquad
    \mathfrak M_{Y,k}
    =
    \mathfrak M_{f,k}
    \ne\varnothing.
\end{equation}
The common minimizer set is compact.

Moreover,
\begin{equation}\label{eq:noise-benchmark}
    V_{Y,k}^{\inf}
    =
    V_{\mathrm{noise}}
    \quad\Longleftrightarrow\quad
    \begin{gathered}
    f(X)=\E[Y\mid X]\text{ admits a sufficient linear}\\
    \text{representation of dimension at most }k.
    \end{gathered}
\end{equation}
Whenever these equivalent conditions hold, the benchmark
$V_{\mathrm{noise}}$ is attained by a $k$-dimensional observation space.
\end{theorem}

\begin{proof}
Proposition~\ref{prop:noise} gives, for every
$S\in\Gr(k,p)$,
\[
    \V_{Y,k}(S)
    =
    V_{\mathrm{noise}}+\V_{f,k}(S).
\]
Taking the infimum over $S$ immediately yields
\[
    V_{Y,k}^{\inf}
    =
    V_{\mathrm{noise}}+V_{f,k}^{\inf}.
\]

The same identity also gives
\[
    \V_{Y,k}(S)-V_{Y,k}^{\inf}
    =
    \V_{f,k}(S)-V_{f,k}^{\inf}.
\]
Hence a subspace minimizes the random-response criterion if and only if it
minimizes the information floor of the conditional mean. Therefore
\[
    \mathfrak M_{Y,k}
    =
    \mathfrak M_{f,k}.
\]
By Theorem~\ref{thm:attainment}, this set is nonempty and compact.

The value identity shows further that
\[
    V_{Y,k}^{\inf}
    =
    V_{\mathrm{noise}}
\]
holds exactly when
\[
    V_{f,k}^{\inf}=0.
\]
Corollary~\ref{cor:sufficiency} identifies the latter condition with the
existence of a sufficient linear representation of $f(X)$ of dimension at
most $k$. Since the zero deterministic floor is attained, the corresponding
$k$-dimensional observation space also attains the random-response benchmark
$V_{\mathrm{noise}}$.
\end{proof}

Thus the role of the noise is particularly simple: it raises the entire
criterion by the constant $V_{\mathrm{noise}}$ without changing its
minimizers. In particular, if the benchmark is attained, every
$S\in\mathfrak M_{Y,k}$ is a conditional-mean sufficient
$k$-dimensional space, and conversely every such space belongs to
$\mathfrak M_{Y,k}$.

The additive representation \eqref{eq:noise-model} is useful for making
this decomposition transparent, but it does not impose an additional
modeling restriction on a general square-integrable response. Indeed,
every $Y\in L^2(\PP)$ can be decomposed into its conditional mean given
$X$ and an orthogonal residual.

\begin{corollary}[An arbitrary square-integrable response]
\label{cor:arbitrary}
Let $X:\Omega\to\R^p$ satisfy $\Law(X)\in\Kclass$, let $Y\in L^2(\PP)$,
and fix $1\le k\le p$. Then there exists a Borel function
$m:\R^p\to\R$ such that
\[
    m(X)
    =
    \E[Y\mid X]
    \qquad
    \PP\text{-a.s.},
\]
and, for every $S\in\Gr(k,p)$,
\begin{equation}\label{eq:arbitrary}
    \V_{Y,k}(S)
    =
    \E[\Var(Y\mid X)]
    +
    \V_{m,k}(S).
\end{equation}
Consequently, $\V_{Y,k}$ is continuous and attains its minimum, with
\[
    \mathfrak M_{Y,k}
    =
    \mathfrak M_{m,k}.
\]
Moreover,
\[
    V_{Y,k}^{\inf}
    =
    \E[\Var(Y\mid X)]
\]
if and only if $m(X)$ admits a sufficient linear representation of
dimension at most $k$.
\end{corollary}

\begin{proof}
Choose a $\sigma(X)$-measurable version of $\E[Y\mid X]$. By the
Doob--Dynkin lemma \cite[Lemma~5]{taraldsen2018}, there exists a Borel
function $m:\R^p\to\R$ such that
\[
    m(X)
    =
    \E[Y\mid X]
    \qquad
    \PP\text{-a.s.}
\]
Conditional Jensen's inequality gives
\[
    \E|m(X)|^2
    \le
    \E|Y|^2,
\]
so $m(X)\in L^2(\PP)$.

Set
\[
    \varepsilon
    =
    Y-m(X).
\]
Then $\varepsilon\in L^2(\PP)$ and
\[
    \E[\varepsilon\mid X]
    =
    0.
\]
Thus the decomposition \eqref{eq:noise-model} holds with $f=m$.
Applying Proposition~\ref{prop:noise} gives
\[
    \V_{Y,k}(S)
    =
    \E[\Var(Y\mid X)]
    +
    \V_{m,k}(S),
\]
which is \eqref{eq:arbitrary}. The continuity, attainment, equality of
minimizer sets, and characterization of the irreducible-noise benchmark
then follow from Theorems~\ref{thm:noisy-continuity} and
\ref{thm:noisy-attainment}.
\end{proof}

The decomposition shows that the conditional mean determines the
minimizing observation spaces for a general response. When
$V_{f,k}^{\inf}=0$ for a deterministic response, its minimizers are
precisely the sufficient $k$-dimensional spaces for $f(X)$. For a general
response $Y$, the analogous statement holds when
$V_{Y,k}^{\inf}=\E[\Var(Y\mid X)]$: the minimizers are precisely the
$k$-dimensional spaces that preserve the conditional mean $m(X)$.

\section{Convergence to the population minimizer set}\label{sec:stability}

The preceding results show that the information floor is continuous and
attains its minimum. A natural question is what can be said about a sequence
of observation spaces whose criterion values approach this minimum. The
spaces in such a sequence need not themselves be minimizers, and the
population minimizer need not be unique. Nevertheless, continuity and
compactness imply that nearly optimal spaces must eventually lie close to
the full set of population minimizers.

Recall that
\[
    \mathfrak M_{f,k}
    =
    \left\{
        S\in\Gr(k,p):
        \V_{f,k}(S)=V_{f,k}^{\inf}
    \right\}.
\]
For a subspace $S\in\Gr(k,p)$, its distance to this set is defined by
\[
    \operatorname{dist}_{\Gr}(S,\mathfrak M_{f,k})
    :=
    \inf_{\widetilde S\in\mathfrak M_{f,k}}
    d_{\Gr}(S,\widetilde S)
    =
    \inf_{\widetilde S\in\mathfrak M_{f,k}}
    \|P_S-P_{\widetilde S}\|_{\op}.
\]
Here $\widetilde S$ ranges over all population minimizers. Since $\mathfrak M_{f,k}$ is nonempty and compact, the infimum
is attained at a minimizing subspace closest to $S$.

\begin{proposition}[Convergence to the minimizer set]
\label{prop:set-stability}
Let $\Law(X)\in\Kclass$, let $f:\R^p\to\R$ be Borel with
$f(X)\in L^2(\PP)$, and fix $1\le k\le p$.
For every sequence $(S_n)_{n\ge1}$ in $\Gr(k,p)$,
\begin{equation}\label{eq:set-stability}
    \V_{f,k}(S_n)
    \xrightarrow[n\to\infty]{}
    V_{f,k}^{\inf}
    \quad\Longleftrightarrow\quad
    \operatorname{dist}_{\Gr}(S_n,\mathfrak M_{f,k})
    \xrightarrow[n\to\infty]{}0.
\end{equation}

Moreover, for every $\delta>0$ such that the set
\[
    A_\delta
    :=
    \left\{
        S\in\Gr(k,p):
        \operatorname{dist}_{\Gr}(S,\mathfrak M_{f,k})
        \ge\delta
    \right\}
\]
is nonempty, we have
\begin{equation}\label{eq:separation}
    \gamma(\delta)
    :=
    \min_{S\in A_\delta}
    \left(
        \V_{f,k}(S)-V_{f,k}^{\inf}
    \right)
    >0.
\end{equation}

The same conclusions hold for every $Y\in L^2(\PP)$,
with $\V_{Y,k}$, $V_{Y,k}^{\inf}$ and $\mathfrak M_{Y,k}$
in place of $\V_{f,k}$, $V_{f,k}^{\inf}$ and
$\mathfrak M_{f,k}$, respectively.
\end{proposition}

\begin{proof}
By Theorem~\ref{thm:attainment}, the minimizer set
$\mathfrak M_{f,k}$ is nonempty and compact. We first establish
the separation property \eqref{eq:separation}, which will be
used to prove the forward implication in
\eqref{eq:set-stability}.

The distance to $\mathfrak M_{f,k}$ is a continuous function
of the observation space. More precisely, it is $1$-Lipschitz.
Indeed, for any $S_1,S_2\in\Gr(k,p)$ and every
$\widetilde S\in\mathfrak M_{f,k}$, the triangle inequality gives
\[
    d_{\Gr}(S_1,\widetilde S)
    \le
    d_{\Gr}(S_1,S_2)
    +
    d_{\Gr}(S_2,\widetilde S).
\]
Taking the infimum over
$\widetilde S\in\mathfrak M_{f,k}$ yields
\[
    \operatorname{dist}_{\Gr}(S_1,\mathfrak M_{f,k})
    \le
    d_{\Gr}(S_1,S_2)
    +
    \operatorname{dist}_{\Gr}(S_2,\mathfrak M_{f,k}).
\]
Interchanging $S_1$ and $S_2$, we obtain
\[
    \operatorname{dist}_{\Gr}(S_2,\mathfrak M_{f,k})
    \le
    d_{\Gr}(S_1,S_2)
    +
    \operatorname{dist}_{\Gr}(S_1,\mathfrak M_{f,k}).
\]
Combining these two inequalities gives
\[
    \left|
        \operatorname{dist}_{\Gr}(S_1,\mathfrak M_{f,k})
        -
        \operatorname{dist}_{\Gr}(S_2,\mathfrak M_{f,k})
    \right|
    \le
    d_{\Gr}(S_1,S_2).
\]
In particular, the distance to the minimizer set is continuous.

For every $\delta>0$, the set
\[
    A_\delta
    =
    \left\{
        S\in\Gr(k,p):
        \operatorname{dist}_{\Gr}(S,\mathfrak M_{f,k})
        \ge\delta
    \right\}
\]
is therefore closed in $\Gr(k,p)$. Since the Grassmannian
is compact by Proposition~\ref{prop:compact}, the set
$A_\delta$ is also compact.

Suppose that $A_\delta$ is nonempty. Consider the excess
prediction error
\[
    S\longmapsto
    \V_{f,k}(S)-V_{f,k}^{\inf}.
\]
This function is continuous by Theorem~\ref{thm:continuity}
and nonnegative by the definition of $V_{f,k}^{\inf}$.
Furthermore, it is strictly positive on $A_\delta$.
Indeed, if
\[
    \V_{f,k}(S)-V_{f,k}^{\inf}=0,
\]
then $S$ is a minimizer, so that
\[
    S\in\mathfrak M_{f,k}
    \qquad\text{and}\qquad
    \operatorname{dist}_{\Gr}(S,\mathfrak M_{f,k})=0.
\]
Since $\delta>0$, such a subspace cannot belong to $A_\delta$.

The excess prediction error is thus a strictly positive
continuous function on the nonempty compact set $A_\delta$.
It follows that its minimum on this set is attained and is
strictly positive:
\[
    \gamma(\delta)
    =
    \min_{S\in A_\delta}
    \left(
        \V_{f,k}(S)-V_{f,k}^{\inf}
    \right)
    >0.
\]
This proves \eqref{eq:separation}.

We now prove the forward implication in
\eqref{eq:set-stability}. Suppose that
\[
    \V_{f,k}(S_n)
    \xrightarrow[n\to\infty]{}
    V_{f,k}^{\inf}.
\]
Fix $\delta>0$. If $A_\delta$ is empty, then every subspace
in $\Gr(k,p)$ has distance less than $\delta$ from
$\mathfrak M_{f,k}$, and in particular
\[
    \operatorname{dist}_{\Gr}(S_n,\mathfrak M_{f,k})
    <\delta
    \qquad\text{for every }n.
\]

If $A_\delta$ is nonempty, then \eqref{eq:separation}
gives $\gamma(\delta)>0$. Since
\[
    \V_{f,k}(S_n)-V_{f,k}^{\inf}
    \xrightarrow[n\to\infty]{}0,
\]
there exists $N$ such that
\[
    \V_{f,k}(S_n)-V_{f,k}^{\inf}
    <
    \gamma(\delta)
    \qquad\text{for every }n\ge N.
\]
By the definition of $\gamma(\delta)$, every subspace
in $A_\delta$ has excess prediction error at least
$\gamma(\delta)$. Consequently, $S_n\notin A_\delta$
for every $n\ge N$, which means that
\[
    \operatorname{dist}_{\Gr}(S_n,\mathfrak M_{f,k})
    <\delta
    \qquad\text{for every }n\ge N.
\]
In either case, the distance is eventually less than
$\delta$. Since $\delta>0$ was arbitrary, we conclude that
\[
    \operatorname{dist}_{\Gr}(S_n,\mathfrak M_{f,k})
    \xrightarrow[n\to\infty]{}0.
\]

For the converse, suppose that
\[
    \operatorname{dist}_{\Gr}(S_n,\mathfrak M_{f,k})
    \xrightarrow[n\to\infty]{}0.
\]
For each $n$, the function
\[
    \widetilde S
    \longmapsto
    d_{\Gr}(S_n,\widetilde S)
\]
is continuous on the nonempty compact set
$\mathfrak M_{f,k}$. Its minimum is therefore attained
at some $\widetilde S_n\in\mathfrak M_{f,k}$, so that
\[
    d_{\Gr}(S_n,\widetilde S_n)
    =
    \operatorname{dist}_{\Gr}(S_n,\mathfrak M_{f,k}).
\]
By assumption,
\[
    d_{\Gr}(S_n,\widetilde S_n)
    \xrightarrow[n\to\infty]{}0.
\]

The criterion $\V_{f,k}$ is continuous on the compact
Grassmannian and hence uniformly continuous. It follows that
\[
    \left|
        \V_{f,k}(S_n)-\V_{f,k}(\widetilde S_n)
    \right|
    \xrightarrow[n\to\infty]{}0.
\]
Since each $\widetilde S_n$ belongs to the minimizer set,
\[
    \V_{f,k}(\widetilde S_n)=V_{f,k}^{\inf}
    \qquad\text{for every }n.
\]
Consequently,
\[
    \left|
        \V_{f,k}(S_n)-V_{f,k}^{\inf}
    \right|
    \xrightarrow[n\to\infty]{}0,
\]
which proves the reverse implication and completes the proof
of \eqref{eq:set-stability}.

Finally, let $Y\in L^2(\PP)$ and choose a Borel function
$m:\R^p\to\R$ such that
\[
    m(X)=\E[Y\mid X]
    \qquad\PP\text{-a.s.}
\]
By Corollary~\ref{cor:arbitrary},
\[
    \V_{Y,k}(S)
    =
    \E[\Var(Y\mid X)]
    +
    \V_{m,k}(S)
    \qquad\text{for every }S\in\Gr(k,p).
\]
Taking the infimum over the Grassmannian gives
\[
    V_{Y,k}^{\inf}
    =
    \E[\Var(Y\mid X)]
    +
    V_{m,k}^{\inf}.
\]
Subtracting these two identities, we obtain
\[
    \V_{Y,k}(S)-V_{Y,k}^{\inf}
    =
    \V_{m,k}(S)-V_{m,k}^{\inf}.
\]
Moreover, Corollary~\ref{cor:arbitrary} gives
\[
    \mathfrak M_{Y,k}=\mathfrak M_{m,k}.
\]
Thus the criteria for $Y$ and $m(X)$ have the same excess
prediction errors and the same minimizer set. Since
$m(X)\in L^2(\PP)$, the conclusions already established
for deterministic responses apply to $m(X)$ and therefore
also to $Y$.
\end{proof}

Proposition~\ref{prop:set-stability} establishes that asymptotic
optimality of the prediction error is equivalent to convergence
in distance to the set of population minimizers. In particular,
every accumulation point of a minimizing sequence belongs to
$\mathfrak M_{f,k}$.

If the minimizer is unique, say
\[
    \mathfrak M_{f,k}=\{S_\star\},
\]
then \eqref{eq:set-stability} reduces to
\[
    \V_{f,k}(S_n)\longrightarrow V_{f,k}^{\inf}
    \quad\Longleftrightarrow\quad
    \|P_{S_n}-P_{S_\star}\|_{\op}\longrightarrow0.
\]
In this case, every minimizing sequence converges to the unique
optimal subspace $S_\star$ in the Grassmannian metric.

When several minimizers exist, different subsequences of a
minimizing sequence may converge to different optimal subspaces.
The appropriate conclusion is therefore convergence in distance
to the set of minimizers, rather than convergence to a single
subspace.

\section{Examples}\label{sec:examples}

The following examples illustrate the distributional assumption and the
resulting prediction criterion. We first construct invariant Radon
reference measures for several families of predictor laws and verify
absolute continuity with respect to them. Theorems~\ref{thm:continuity}
and~\ref{thm:attainment} then apply to every Borel response that is square
integrable under the corresponding law. We subsequently calculate the
information floor explicitly for two such distributions.

We use the notation $\lambda_p$ for Lebesgue measure on $\R^p$ and
$\tau_r$ for surface measure on $r\mathbb{S}^{p-1}$, as in
Section~\ref{sec:setting}.

\subsection{Admissible predictor laws}\label{subsec:examples}

\begin{example}[Ordinary Lebesgue densities]
\label{ex:lebesgue}
Take $\lambda=\lambda_p$. Lebesgue measure is Radon, and for every
$Q\in O(p)$ the change-of-variables formula gives
\[
    Q_\#\lambda_p=\lambda_p,
\]
because $|\det Q|=1$.

Now suppose that
\[
    \mu(dx)=\rho(x)\,dx,
    \qquad
    \rho\ge0,
    \qquad
    \int_{\R^p}\rho(x)\,dx=1.
\]
If $\lambda_p(A)=0$, then
\[
    \mu(A)=\int_A\rho(x)\,dx=0.
\]
Thus $\mu\ll\lambda_p$ and hence $\mu\in\Kclass$.

Notice that the predictor law itself need not be rotation invariant.
For example, every nondegenerate anisotropic Gaussian distribution belongs
to this class, even though its density may favor particular directions.
\end{example}

\begin{example}[Nonuniform surface densities]
\label{ex:sphere}
Let $r>0$ and take
\[
    \lambda=\tau_r.
\]
Surface measure on $r\mathbb{S}^{p-1}$ is a finite Radon measure on $\R^p$.
Orthogonal transformations preserve both the sphere and its Hausdorff
measure, so
\[
    Q_\#\tau_r=\tau_r
    \qquad
    \text{for every }Q\in O(p).
\]

Let $g\ge0$ be Borel and normalized by
\[
    \int_{r\mathbb{S}^{p-1}} g\,d\tau_r=1.
\]
Then
\[
    \mu=g\tau_r
\]
is a probability measure. If $\tau_r(A)=0$, then
\[
    \mu(A)=\int_Ag\,d\tau_r=0,
\]
so $\mu\ll\tau_r$ and therefore $\mu\in\Kclass$.

A simple nonuniform example is
\[
    g(x)
    =
    \frac{1+a x_1/r}
         {\tau_r(r\mathbb{S}^{p-1})},
    \qquad
    x\in r\mathbb{S}^{p-1},
    \qquad
    0<|a|<1.
\]
Since $|x_1|\le r$, the numerator is strictly positive. Moreover, symmetry
of the sphere gives
\[
    \int_{r\mathbb{S}^{p-1}}x_1\,d\tau_r=0,
\]
and hence
\[
    \int_{r\mathbb{S}^{p-1}}g\,d\tau_r=1.
\]
Thus the probability law may favor one direction even though the reference
measure is fully orthogonally invariant. Figure~\ref{fig:reference}
illustrates this distinction. Surface-supported distributions of this kind
are standard in directional statistics \cite[Chapter~9]{mardia2000}.
\end{example}

\begin{example}[Finite or countable spherical-shell mixtures]
\label{ex:shells}
Let $(r_j)_{j\in\mathcal J}$ be a finite or countable family
of distinct positive radii, where $\mathcal J$ is either
$\{1,\ldots,J\}$ for some positive integer $J$ or
$\mathbb N=\{1,2,\ldots\}$. Let $a_j>0$ for every
$j\in\mathcal J$, and define
\[
    \lambda=\sum_{j\in\mathcal J}a_j\tau_{r_j}.
\]
Assume that
\begin{equation}\label{eq:shell-local}
    \sum_{\substack{j\in\mathcal J\\r_j\le R}}
    a_j\tau_{r_j}(r_j\mathbb{S}^{p-1})
    <\infty
    \qquad\text{for every }R>0.
\end{equation}
This condition guarantees finite mass on compact sets. Indeed, every compact
subset of $\R^p$ lies in some ball $\overline \Ball(0,R)$, and only the shells
with $r_j\le R$ can intersect that ball. Hence
\eqref{eq:shell-local} gives
\[
    \lambda(K)<\infty
\]
for every compact $K$.

The measure is Borel by countable additivity of its nonnegative summands,
and the regularity theorem for Borel measures finite on compact sets makes
it Radon \cite[Theorem~7.8]{folland1999}. It is also orthogonally invariant,
because for every Borel set $A$,
\[
\begin{aligned}
    \lambda(Q^{-1}A)
    &=
    \sum_{j\in\mathcal J} a_j\tau_{r_j}(Q^{-1}A)\\
    &=
    \sum_{j\in\mathcal J} a_j\tau_{r_j}(A)
    =
    \lambda(A).
\end{aligned}
\]

Now let $b_j\ge0$ with
\[
    \sum_{j\in\mathcal J} b_j=1,
\]
and let each $g_j$ be a normalized nonnegative surface density on
$r_j\mathbb{S}^{p-1}$. Define
\[
    \mu
    =
    \sum_{j\in\mathcal J}b_jg_j\tau_{r_j}.
\]
If $\lambda(A)=0$, then every nonnegative term in
\[
    \sum_{j\in\mathcal J} a_j\tau_{r_j}(A)
\]
must vanish. Since $a_j>0$,
\[
    \tau_{r_j}(A)=0
    \qquad
    \text{for every }j,
\]
and consequently
\[
    \int_A g_j\,d\tau_{r_j}=0.
\]
Thus $\mu(A)=0$, proving $\mu\ll\lambda$ and hence $\mu\in\Kclass$.

The local-finiteness condition can always be enforced, for example by
choosing
\[
    a_j
    =
    \frac{2^{-j}}
         {\tau_{r_j}(r_j\mathbb{S}^{p-1})}.
\]
Then the contribution of the shells inside any bounded ball is at most
$\sum_{j\in\mathcal J}2^{-j}<\infty$, even if the radii have accumulation points.
\end{example}

\begin{example}[An arbitrary radial reference law]
\label{ex:radial}
Let $U$ be uniform on $\mathbb{S}^{p-1}$ and let $R\ge0$ be independent of $U$,
with an arbitrary probability distribution. Set
\[
    X_0=RU,
    \qquad
    \lambda=\Law(X_0).
\]
Since $\lambda$ is a Borel probability measure on $\R^p$, it is Radon.

For any $Q\in O(p)$,
\[
    QU\overset{d}{=}U.
\]
Because $R$ is independent of $U$, it is also independent of $QU$, and
therefore
\[
    QX_0
    =
    R(QU)
    \overset{d}{=}
    RU
    =
    X_0.
\]
Hence
\[
    Q_\#\lambda=\lambda,
\]
so $\lambda\in\InvariantRefs$.

No regularity of the radial distribution is required. The law of $R$ may
be absolutely continuous, discrete, singular continuous, or any mixture of
these, and it may place positive mass at zero.

More generally, if $\rho\ge0$ is Borel and
\[
    \int\rho\,d\lambda=1,
\]
then
\[
    \mu=\rho\lambda
\]
belongs to $\Kclass$. The density $\rho$ may alter both the radial and the
angular weighting without changing the invariant reference measure.
\end{example}

\begin{example}[A singular-continuous radial distribution]
\label{ex:cantor}
Let $T$ have the standard Cantor distribution on the middle-thirds Cantor
set $\mathcal{C}_{Cantor}\subset[0,1]$. Put
\[
    R=1+T
\]
and let $U$ be independent and uniform on $\mathbb{S}^{p-1}$. By
Example~\ref{ex:radial},
\[
    \lambda=\Law(RU)
\]
is an invariant Radon probability measure. Taking $\mu=\lambda$ gives
$\mu\in\Kclass$ immediately.

The law is concentrated on
\[
    A
    =
    \left\{
        x\in\R^p:
        \|x\|\in1+\mathcal{C}_{Cantor}
    \right\}.
\]
The set $1+\mathcal{C}_{Cantor}$ has one-dimensional Lebesgue measure zero. For $p\ge2$,
polar integration gives
\[
\begin{aligned}
    \lambda_p(A)
    &=
    \int_{\mathbb{S}^{p-1}}
    \int_0^\infty
    \mathbf 1_{1+\mathcal{C}_{Cantor}}(r)r^{p-1}\,dr\,d\tau_1(u)\\
    &=
    \tau_1(\mathbb{S}^{p-1})
    \int_{1+\mathcal{C}_{Cantor}}r^{p-1}\,dr
    =
    0.
\end{aligned}
\]
For $p=1$,
\[
    A=(1+\mathcal{C}_{Cantor})\cup(-1-\mathcal{C}_{Cantor}),
\]
which again has Lebesgue measure zero.

Since $\mu(A)=1$ and $\lambda_p(A)=0$, the law $\mu$ is singular with
respect to $\lambda_p$. It nevertheless belongs to $\Kclass$. This example
shows that the admissible class strictly contains the class of predictor
laws with Lebesgue densities.
\end{example}

\begin{example}[Mixed volume and surface components]
\label{ex:mixed}
Let
\[
    a_0,a_1,\ldots,a_J>0
\]
and let $r_1,\ldots,r_J>0$. Define
\[
    \lambda
    =
    a_0\lambda_p
    +
    \sum_{j=1}^J a_j\tau_{r_j}.
\]
Every component is an invariant Radon measure, and therefore so is their
finite sum.

Let $b_j\ge0$ satisfy
\[
    \sum_{j=0}^J b_j=1,
\]
let $\rho_0$ be a probability density with respect to Lebesgue measure, and
let $g_j$ be normalized surface densities on $r_j\mathbb{S}^{p-1}$. Define
\[
    \mu
    =
    b_0\rho_0\lambda_p
    +
    \sum_{j=1}^J b_jg_j\tau_{r_j}.
\]
If $\lambda(A)=0$, then nonnegativity of the summands and positivity of the
coefficients imply
\[
    \lambda_p(A)=0,
    \qquad
    \tau_{r_j}(A)=0
    \quad
    \text{for every }j.
\]
All corresponding probability components therefore assign zero mass to
$A$, and hence
\[
    \mu(A)=0.
\]
Thus $\mu\ll\lambda$ and $\mu\in\Kclass$.

This construction allows a single predictor law to have both a
full-dimensional component and mass concentrated on lower-dimensional
surfaces. A concrete two-dimensional example is studied below.
\end{example}

\begin{example}[A component at the origin]
\label{ex:origin}
The Dirac probability measure $\delta_0$ is Radon and invariant under every
orthogonal transformation:
\[
    Q_\#\delta_0
    =
    \delta_{Q0}
    =
    \delta_0.
\]
Consequently,
\[
    \delta_0+\tau_r
    \qquad\text{and}\qquad
    \delta_0+\lambda_p
\]
are invariant Radon measures.

For example, let
\[
    \mu
    =
    b\delta_0+(1-b)g\tau_r,
    \qquad
    0\le b\le1,
\]
where $g$ is a normalized surface density. If
\[
    (\delta_0+\tau_r)(A)=0,
\]
then both
\[
    \delta_0(A)=0
    \qquad\text{and}\qquad
    \tau_r(A)=0.
\]
Hence $\mu(A)=0$, and therefore
\[
    \mu\ll\delta_0+\tau_r.
\]
The same argument gives
$b\delta_0+(1-b)\rho\lambda_p\ll\delta_0+\lambda_p$ for every Lebesgue
probability density $\rho$. Thus both mixtures belong to $\Kclass$.
\end{example}

For $p\ge2$, the origin is the only possible location of a point mass
under a law in $\Kclass$. Indeed, if an invariant Radon reference $\lambda$
assigned positive mass $a$ to a nonzero point $x$, invariance would give
the same mass $a$ to every point on the sphere of radius $\|x\|$. Taking
arbitrarily many distinct points on this compact sphere contradicts finite
mass on compact sets. Hence $\lambda(\{x\})=0$ for every $x\ne0$, and the
same holds for each $\mu\ll\lambda$.

\subsection{Explicit calculations of the information floor}\label{subsec:worked}

The preceding examples verify membership in $\Kclass$. We now compute the
information floor explicitly in two simple two-dimensional cases. The aim is
to show how the abstract criterion depends on the observation space and to
illustrate the conclusions on attainment and irreducible noise.

Throughout this subsection,
\[
    p=2,
    \qquad
    k=1.
\]
A one-dimensional observation space can be represented by
\[
    b_\theta
    =
    (\cos\theta,\sin\theta)^\top,
    \qquad
    0\le\theta<\pi.
\]
Let
\[
    b_\theta^\perp
    =
    (-\sin\theta,\cos\theta)^\top,
\]
and define
\begin{equation}\label{eq:angle-coordinates}
    S_\theta
    =
    \operatorname{span}(b_\theta),
    \qquad
    Z_\theta
    =
    b_\theta^\top X,
    \qquad
    W_\theta
    =
    (b_\theta^\perp)^\top X.
\end{equation}
The interval $[0,\pi)$ is sufficient because
$b_\theta$ and $-b_\theta$ span the same line.

Since $(b_\theta,b_\theta^\perp)$ is an orthonormal basis of $\R^2$,
\begin{equation}\label{eq:angle-response}
    X
    =
    b_\theta Z_\theta
    +
    b_\theta^\perp W_\theta,
    \qquad
    X_1
    =
    \cos\theta\,Z_\theta
    -
    \sin\theta\,W_\theta.
\end{equation}
We write
\[
    V_f(\theta)
    =
    \V_{f,1}(S_\theta),
\]
and use $V_Y(\theta)$ for the corresponding random-response criterion.

\begin{example}[Information floor on the unit circle]
\label{ex:worked-circle}
Let
\[
    X \sim \operatorname{Unif}(\mathbb{S}^1),
    \qquad
    f(x)=x_1.
\]
The predictor law is
\[
    \mu=\frac{1}{2\pi}\tau_1,
\]
so $\mu\in\mathfrak K_2$. It is nevertheless singular with respect to
two-dimensional Lebesgue measure, because
\[
    \lambda_2(\mathbb{S}^1)=0
    \qquad\text{and}\qquad
    \mu(\mathbb{S}^1)=1.
\]
The response is square integrable because $|X_1|\le1$ almost surely.

To compute the information floor, consider reflection across the line
$S_\theta$:
\[
    R_\theta
    =
    b_\theta b_\theta^\top
    -
    b_\theta^\perp(b_\theta^\perp)^\top.
\]
This reflection leaves $Z_\theta$ unchanged and changes the sign of
$W_\theta$. Since the uniform distribution on the circle is invariant under
orthogonal transformations,
\[
    (Z_\theta,W_\theta)
    \overset{d}{=}
    (Z_\theta,-W_\theta).
\]
Hence, for every bounded Borel function $\psi$,
\[
\begin{aligned}
    \E[W_\theta\psi(Z_\theta)]
    &=
    \E[-W_\theta\psi(Z_\theta)]\\
    &=
    -\E[W_\theta\psi(Z_\theta)],
\end{aligned}
\]
and therefore
\[
    \E[W_\theta\psi(Z_\theta)]=0.
\]
These identities characterize
\[
    \E[W_\theta\mid Z_\theta]=0
    \qquad
    \PP\text{-a.s.}
\]

Using \eqref{eq:angle-response},
\[
    \E[X_1\mid Z_\theta]
    =
    \cos\theta\,Z_\theta,
\]
so
\[
    X_1-\E[X_1\mid Z_\theta]
    =
    -\sin\theta\,W_\theta.
\]
Rotational symmetry gives equal second moments for $Z_\theta$ and
$W_\theta$, while
\[
    Z_\theta^2+W_\theta^2=1
    \qquad
    \PP\text{-a.s.}
\]
Thus
\[
    \E[W_\theta^2]
    =
    \frac12,
\]
and consequently
\begin{equation}\label{eq:circle-floor}
    V_f(\theta)
    =
    \frac12\sin^2\theta.
\end{equation}

For example,
\[
\begin{array}{c|ccccc}
    \theta
    &0&\pi/6&\pi/4&\pi/3&\pi/2\\
    \hline
    V_f(\theta)
    &0&0.125&0.25&0.375&0.5
\end{array}
\]
as follows directly from \eqref{eq:circle-floor}.

The minimum is zero and is attained at
\[
    S_0=\operatorname{span}(e_1).
\]
At this space the observed coordinate is $X_1$ itself, so the example also
illustrates Corollary~\ref{cor:sufficiency}: the minimizing observation is
an exact sufficient representation.

\begin{figure}[htbp]
    \centering
    \includegraphics[width=.78\textwidth]{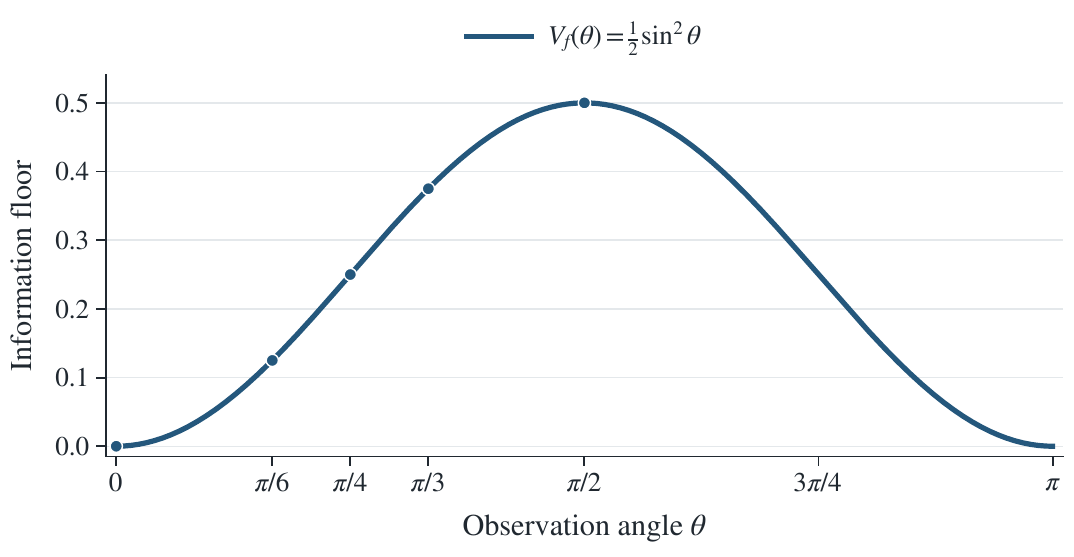}
    \caption{Exact information floor for
    $X \sim \operatorname{Unif}(\mathbb{S}^1)$ and $f(x)=x_1$.
    The endpoints $\theta=0$ and $\theta=\pi$ represent the same
    unoriented line in $\Gr(1,2)$.}
    \label{fig:circle-floor}
\end{figure}
\end{example}

\begin{example}[A mixed-dimensional law with irreducible noise]
\label{ex:worked-mixed}
Let $X$ have the probability law
\begin{equation}\label{eq:worked-mixture}
    \mu
    =
    \frac12N(0,I_2)
    +
    \frac12\operatorname{Unif}(\mathbb{S}^1),
\end{equation}
and let $f(x)=x_1$.
The Gaussian component has density
\[
    \frac{1}{2\pi}
    \exp\!\left(-\frac{\|x\|^2}{2}\right)
\]
with respect to $\lambda_2$, while the circle component has density
$(2\pi)^{-1}$ with respect to $\tau_1$. Hence
\[
    \mu
    \ll
    \lambda_2+\tau_1,
\]
and therefore $\mu\in\mathfrak K_2$. Both components have finite second
moments. In particular,
\[
    \E[X_1^2]=\frac12\cdot1+\frac12\cdot\frac12=\frac34,
\]
so the response $f(X)=X_1$ is square integrable.

\begin{figure}[t]
    \centering
    \includegraphics[width=.62\textwidth]{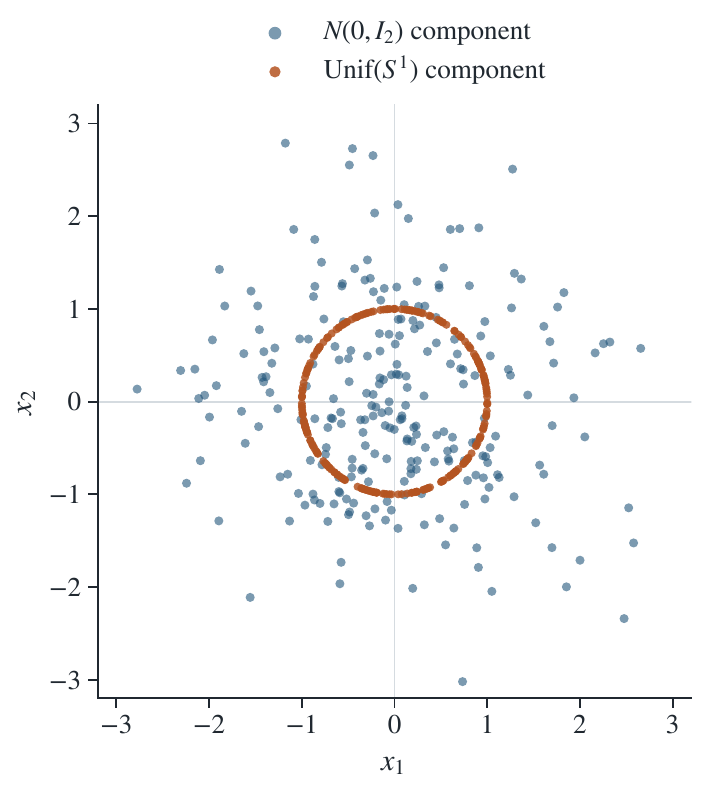}
    \caption{Illustration of the mixed predictor law in
    \eqref{eq:worked-mixture}. The points are illustrative draws from
    the Gaussian and uniform-circle components, each with probability
    weight $1/2$. The prediction errors are calculated analytically for
    the exact population law.}
    \label{fig:mixed-law}
\end{figure}

Both components are orthogonally invariant, and therefore the mixture is
invariant under the reflection $R_\theta$ used in
Example~\ref{ex:worked-circle}. The same symmetry argument gives
\[
    \E[W_\theta\mid Z_\theta]=0
\]
and hence
\[
    \E[X_1\mid Z_\theta]
    =
    \cos\theta\,Z_\theta.
\]

Under the Gaussian component,
\[
    \E[W_\theta^2]=1,
\]
whereas under the uniform-circle component,
\[
    \E[W_\theta^2]=\frac12.
\]
Averaging with the two mixture weights gives
\[
    \E[W_\theta^2]
    =
    \frac12\cdot1
    +
    \frac12\cdot\frac12
    =
    \frac34.
\]
Therefore
\begin{equation}\label{eq:mixed-floor}
    V_f(\theta)
    =
    \frac34\sin^2\theta.
\end{equation}

Let $\varepsilon$ be independent of $X$ and normally distributed
with mean zero and variance $0.2$. Set
\[
    Y=X_1+\varepsilon.
\]

Then
\[
    \E[\varepsilon\mid X]=0,
    \qquad
    \E[\varepsilon^2]=0.2.
\]
Proposition~\ref{prop:noise} therefore gives
\begin{equation}\label{eq:mixed-noisy-floor}
    V_Y(\theta)
    =
    0.2+\frac34\sin^2\theta.
\end{equation}
The same formula holds for any square-integrable residual satisfying
\[
    \E[\varepsilon\mid X]=0,
    \qquad
    \E[\varepsilon^2]=0.2.
\]

At the representative angles,
\[
\begin{array}{c|ccccc}
    \theta
    &0&\pi/6&\pi/4&\pi/3&\pi/2\\
    \hline
    V_f(\theta)
    &0&0.1875&0.375&0.5625&0.75\\
    V_Y(\theta)
    &0.2&0.3875&0.575&0.7625&0.95
\end{array}
\]

The two criteria have exactly the same minimizing line,
\[
    \operatorname{span}(e_1).
\]
The deterministic minimum is zero, while the random-response minimum is
\[
    V_{\mathrm{noise}}=0.2.
\]
Thus the residual noise shifts the entire information-floor curve upward by
a constant without changing the minimizing observation space, exactly as
described by Theorem~\ref{thm:noisy-attainment}.

\begin{figure}[htbp]
    \centering
    \includegraphics[width=.78\textwidth]{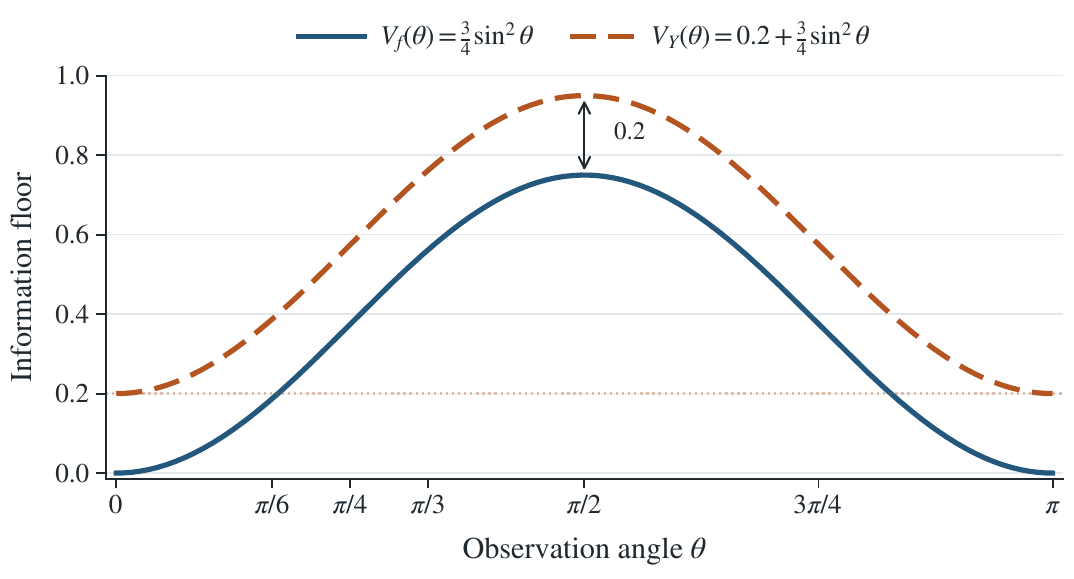}
    \caption{Deterministic and random-response information floors for the
    half-Gaussian, half-circle mixture. The constant vertical difference is
    the irreducible-noise term $V_{\mathrm{noise}}=0.2$. Both criteria are
    minimized at $\operatorname{span}(e_1)$.}
    \label{fig:mixed-floor}
\end{figure}
\end{example}

The examples show how the same population criterion applies to predictor
laws with different distributional structures. In the two explicit
calculations, its dependence on the observation line is continuous and
the minimum is attained. In the second calculation, the conditionally
mean-zero residual increases the criterion by a constant and leaves the
minimizing subspace unchanged.

\section{Conclusion}\label{sec:conclusion}

We have established continuity of the population squared-error criterion
for linear dimension reduction under domination by an orthogonally
invariant Radon measure. The result holds for every Borel function
$f:\R^p\to\R$ with $f(X)\in L^2(\PP)$. It covers predictor laws with Lebesgue densities, laws with densities
relative to spherical surface measures, singular radial laws, and
mixtures of these components, possibly including a point mass
at the origin.

The proof uses the Radon property and invariance of the reference measure
to establish strong continuity of composition in $L^1(\lambda)$. This
allows nearby observation spaces to be compared through total-variation
convergence of their projected probability and response measures. A
variational representation of the squared norm of the conditional mean
then gives continuity for bounded responses, and uniform truncation
extends the result to square-integrable responses.

Continuity on the compact Grassmannian ensures that the population minimum
is attained at every prescribed dimension. For a deterministic response,
a zero minimum characterizes exact sufficient linear representations, and
the minimizer set consists precisely of the sufficient subspaces of that
dimension. Every population minimizing sequence approaches this compact
set in Grassmannian distance, whether the optimum is zero or positive.

For a general square-integrable response $Y$, the prediction criterion is
the sum of the irreducible error $\E[\Var(Y\mid X)]$ and the criterion
for the conditional mean. The latter determines the minimizing spaces,
and the irreducible benchmark is attained precisely when the conditional
mean admits a sufficient representation of dimension at most $k$.
Together, these results give a common population theory for the prediction
criterion across absolutely continuous, singular, and mixed-dimensional
predictor laws.

\begingroup
\interlinepenalty=10000
\raggedright
\bibliographystyle{plainnat}
\bibliography{references_invariant_radon_empirical_revised}
\endgroup
\end{document}